\documentclass[11pt,a4paper]{amsart}
\usepackage{amsmath,amssymb,amsfonts}
\usepackage{a4wide,booktabs,tabularx,enumerate,aliascnt}
\usepackage{microtype}
\usepackage{caption}
\usepackage[breaklinks=true,hidelinks]{hyperref}
\usepackage[capitalize]{cleveref}

\newtheorem{thm}{Theorem}[section]
\newtheorem*{thm*}{Theorem}
\newaliascnt{prop}{thm}
\newtheorem{prop}[prop]{Proposition}
\aliascntresetthe{prop}
\newaliascnt{lem}{thm}
\newtheorem{lem}[lem]{Lemma}
\aliascntresetthe{lem}
\newaliascnt{cor}{thm}
\newtheorem{cor}[cor]{Corollary}
\aliascntresetthe{cor}

\theoremstyle{definition}
\newaliascnt{definition}{thm}
\newtheorem{definition}[definition]{Definition}
\aliascntresetthe{definition}
\newaliascnt{expl}{thm}
\newtheorem{expl}[expl]{Example}
\aliascntresetthe{expl}
\newaliascnt{conj}{thm}

\aliascntresetthe{conj}
\newaliascnt{rem}{thm}
\newtheorem{rem}[rem]{Remark}
\aliascntresetthe{rem}

\crefname{thm}{Theorem}{Theorems}
\crefname{prop}{Proposition}{Propositions}
\crefname{lem}{Lemma}{Lemmas}
\crefname{cor}{Corollary}{Corollaries}
\crefname{definition}{Definition}{Definitions}
\crefname{expl}{Example}{Examples}
\crefname{conj}{Conjecture}{Conjectures}
\crefname{rem}{Remark}{Remarks}
\numberwithin{equation}{section}

\newcommand{\Z}{\mathbb Z}
\newcommand{\F}{\mathbb F}
\newcommand{\Q}{\mathbb Q}
\newcommand{\PP}{\mathbb P}
\newcommand{\U}{\mathcal U}

\newcommand{\abs}[1]{\left\lvert#1\right\rvert}

\newcommand{\multiset}[1]{\left\{\!\left\{#1\right\}\!\right\}}
\DeclareMathOperator{\Spec}{Spec}
\DeclareMathOperator{\mult}{mult}
\DeclareMathOperator{\Gal}{Gal}
\DeclareMathOperator{\rank}{rank}
\DeclareMathOperator{\nullity}{nullity}
\newcommand{\Nm}{\operatorname{Nm}}

\newsavebox{\tildeoverbox}
\DeclareRobustCommand{\tildeover}[1]{\leavevmode
  \sbox{\tildeoverbox}{#1}%
  \rlap{\hbox to\wd\tildeoverbox{\hss
    \raise\dimexpr\ht\tildeoverbox-1.25ex\relax\hbox{\~{}}\hss}}%
  \usebox{\tildeoverbox}}

\hypersetup{
  pdftitle={Power-residue Fekete polynomials and Cayley graphs},
  pdfauthor={Trinh Duy Binh, Nguyen Duy Tan},
  pdfsubject={Canonical reduction, Gaussian periods, norms of periods, and spectral multiplicities},
  pdfkeywords={power residues, Cayley graphs, Gaussian periods, Heilbronn sums, spectral multiplicities}
}

\title[Power-residue Fekete polynomials and Cayley graphs]
{Power-residue Fekete polynomials and Cayley graphs}

\author{Trinh Duy Binh\textsuperscript{1,2}}
\author{Nguy\tildeover{\^e}n Duy T\^{a}n\textsuperscript{1}}

\address{\textsuperscript{1}Faculty of Mathematics and Informatics, Hanoi University of
Science and Technology, 1 Dai Co Viet Road, Hanoi, Vietnam}
\address{\textsuperscript{2}Department of Mathematics, FPT University, Hoa Lac Hi-Tech Park,
Km29 Thang Long Boulevard, Hanoi, Vietnam}

\email[Trinh Duy Binh]{binh.td250028d@sis.hust.edu.vn}
\email[Nguy\tildeover{\^e}n Duy T\^{a}n]{tan.nguyenduy@hust.edu.vn}

\thanks{NDT is partially supported by the Vietnam National Foundation for Science and
Technology Development (NAFOSTED) under grant number 101.04-2023.21.}

\subjclass[2020]{Primary 11L05, 05C50; Secondary 11R18, 11R29, 05C25, 11T22}
\keywords{$\ell$-th power residues, unitary Cayley graph, Gaussian period,
cyclotomic polynomial, Heilbronn sum, spectral multiplicity, graph blow-up}

\begin{document}
\raggedbottom

\begin{abstract}
For an odd positive integer $\ell$, we study Fekete polynomials supported
on the $\ell$-th power units modulo $N$ and their associated Cayley graphs.
Canonical reduction determines the cyclotomic factors whose orders divide
the modulus. We also establish an upper bound on cyclotomic orders and
an exact multiplicity criterion above a threshold determined by the
canonical modulus. At each odd prime the canonical period polynomials
are Eisenstein after a shift by the local degree. We determine when
products of local eigenvalues coincide and compute their multiplicities.
The largest multiplicity at the canonical modulus equals the degree of
the graph. We also prove congruences and divisibility properties for the
norms of canonical periods and give formulas for the number of spanning
trees.
\end{abstract}

\maketitle

\section{Introduction}

Let $\ell$ be an odd positive integer and $N\ge2$. We identify residues
modulo $N$ with $\{0,1,\ldots,N-1\}$ and put
\[
    \U_N=(\Z/N)^\times,
    \qquad H_{\ell,N}=\U_N^\ell,
    \qquad F_{\ell,N}(x)=\sum_{a\in H_{\ell,N}}x^a,
\]
and $h_n=|H_{\ell,n}|$ for every $n\ge2$.
The $\ell$-unitary Cayley graph
$\Gamma_{\ell,N}=\operatorname{Cay}(\Z/N,H_{\ell,N})$ is undirected and
connected, since $\pm1\in H_{\ell,N}$, and its adjacency eigenvalues are
the values $F_{\ell,N}(\zeta_N^a)$, $a\in\Z/N$, where
$\zeta_n=e^{2\pi i/n}$. Thus the cyclotomic factors of $F_{\ell,N}$ of
order dividing $N$ correspond to zero eigenvalues, and the arithmetic of
$F_{\ell,N}$ governs the spectrum.

For $\ell=1$, $F_{1,N}$ is the Fekete polynomial of the principal
Dirichlet character modulo $N$ \cite{chidambaram2023fekete}. The
classical Fekete polynomial $\sum_{a=1}^{r-1}\left(\frac ar\right)x^a$
has a long history, and its arithmetic and that of its generalizations
were studied in \cite{MTT3,MTT4}. Unitary Cayley graphs and their
spectra were studied in \cite{klotz2007some,LiuZhou2012}, quadratic
analogues in \cite{liu2015quadratic,huang2022quadratic}, and higher-power
analogues by Podest\'a and Videla
\cite{PodestaVidela2023Waring,PodestaVidela2025Spectral,PodestaVidela2026}
and, for $\ell=p$, by Nguyen and T\^an \cite{TT}. Here $\ell$ is an
arbitrary odd integer, and a prime may divide both $N$ and $\ell$.

Let $\PP$ denote the set of primes. Everything is governed by the
canonical modulus
\begin{equation}\label{eq:intro-canonical}
    M=N_\ell^*=
    \prod_{\substack{r\in\PP\\r\mid N}}r^{b_r},
    \qquad b_r=\min\{v_r(N),v_r(\ell)+1\},
    \qquad m=N/M,
\end{equation}
and, for an odd prime $q$, by
$g_q=\gcd(\ell,q-1)$ and $k_q=(q-1)/g_q$. Our main results are the
following.

\begin{enumerate}
\item \textit{Canonical reduction} (\Cref{sec:local}). The set
$H_{\ell,N}$ is the full inverse image of $H_{\ell,M}$; hence
$F_{\ell,N}(x)/(x^N-1)=F_{\ell,M}(x)/(x^M-1)$ and
$\Gamma_{\ell,N}\simeq\Gamma_{\ell,M}^{(m)}$. This was known for
$\gcd(\ell,N)=1$ \cite{PodestaVidela2023Waring,PodestaVidela2026} and for
$\ell=p$ \cite{TT}, and for $\ell=1$ the polynomial identity is
\cite[Proposition~2.1]{chidambaram2023fekete}; the new point is the
depth $v_r(\ell)+1$ at each prime.

\item \textit{Cyclotomic factors} (\Cref{sec:cyclotomic}). For $d\mid N$,
$\Phi_d\mid F_{\ell,N}$ if and only if $d\nmid M$. Every cyclotomic
factor $\Phi_d$ of $F_{\ell,N}$ satisfies $d\le2N-h_N-2$, with the
equality case determined; all factors of order $d>2M-h_M-2$, and the
multiplicities at prime-power orders, are controlled
(\Cref{thm:cyclotomic-order-bound,prop:high-order-cyclotomic-rigidity,prop:prime-power-multiplicity-bound,cor:simple-prime-power}).

\item \textit{Periods and spectra} (\Cref{sec:periods,sec:spectrum}).
At an odd prime $r$ the local eigenvalues are $k_r$ and Gaussian periods
of levels $r^c$, $1\le c\le v_r(\ell)+1$; the levels $c\ge2$ occur only
when $r\mid\ell$. The shifted period polynomials are Eisenstein at $r$
(\Cref{thm:Eisenstein}), which gives the distinctness of the periods and
exact $r$-adic valuations. Together with the tensor decomposition of
\cite{PodestaVidela2026}, this gives the spectrum
(\Cref{thm:complete-spectrum}); for $\ell=1$ it recovers that of the
unitary Cayley graph.

\item \textit{Collisions and multiplicities}
(\Cref{sec:collisions,sec:multiplicities}). Two products of local
eigenvalues coincide only through exchanges $k_r\leftrightarrow-1$ at
primes with $g_r=1$, together with a sign at $2$
(\Cref{thm:spectral-collisions}). We obtain the number of distinct
eigenvalues and all multiplicities
(\Cref{thm:distinct-eigenvalues,thm:weighted-multiplicity}), and show
that the largest multiplicity at $M$ equals the degree $h_M$, attained
exactly by products of Gaussian periods
(\Cref{thm:maximum-spectral-multiplicity,cor:maximum-blowup}).

\item \textit{Norms and spanning trees}
(\Cref{sec:norms,sec:trees}). The norm of a canonical period $\eta$ of
level $r^c$ satisfies $\Nm(\eta)\equiv-g_r^{-g_r}\pmod r$ and is
determined modulo $r^c$, and a prime that is inert in the period field
never divides it. This extends Fouch\'e's results on Heilbronn sums
\cite{Fouche1984} to all canonical periods
(\Cref{thm:norm-congruence,thm:norm-divisors}). For prime-power moduli,
$\tau(\Gamma_{\ell,r^c})=r^{c(k-1)}Q^k$ with arithmetic restrictions on
$Q$ (\Cref{thm:tree-prime-power}), and in general
$M\tau(\Gamma_{\ell,M})$ is $(2h_M)^{\varepsilon}$ times a
$\gcd(k_r)$-th power (\Cref{thm:tree-power}).
\end{enumerate}
To our knowledge, the depth $v_r(\ell)+1$ in (1), items (2) and (4), the
Eisenstein property in (3) and the extensions in (5) are new.
\Cref{sec:further} records some questions.

\section{The canonical modulus}
\label{sec:local}

For a prime $r$ and an integer $a \ge 1$, write
$\mathcal{U}_{r^a} = (\mathbb{Z}/r^a)^\times$.
We retain the notation $g_r$ and $k_r$ from the introduction;
they are defined only for odd primes $r$.
When a single odd prime $r$ is fixed, we write
$g = g_r$ and $k = k_r$.

For a prime $p$ and a nonzero integer $n$, $v_p(n)$ denotes the exponent
of $p$ in $|n|$. For $d\ge1$ and a nonzero $F\in\Q[x]$, $v_{\Phi_d}(F)$
denotes the multiplicity of the cyclotomic polynomial $\Phi_d$ as a
factor of $F$.

\subsection{Local power images and canonical reduction}

\begin{lem}[Size and reduction of local power subgroups]\label{lem:local-image}
Let $r$ be a prime, $a\ge1$, $t=v_r(\ell)$, and
$b=\min\{a,t+1\}$.
\begin{enumerate}
\item [(i)] If $r$ is odd, then
\begin{equation}\label{eq:local-image-order}
 \abs{H_{\ell,r^a}}
 =r^{a-b}k_r.
\end{equation}
Moreover,
\begin{equation}\label{eq:local-preimage-odd}
 H_{\ell,r^a}
 =\rho_{a,b}^{-1}(H_{\ell,r^b}),
\end{equation}
where $\rho_{a,b}:\U_{r^a}\to\U_{r^b}$ is the reduction map.  In particular, whenever
$1\le c\le d\le t+1$, reduction modulo $r^c$ induces an isomorphism
\begin{equation}\label{eq:canonical-local-isomorphism}
 H_{\ell,r^d}\xrightarrow{\ \sim\ }H_{\ell,r^c}.
\end{equation}
\item [(ii)] If $r=2$, then $b=1$ and $H_{\ell,2^a}=\U_{2^a}$.
\end{enumerate}
In either case,
\begin{equation}\label{eq:local-preimage}
 u\in H_{\ell,r^a}
 \quad\Longleftrightarrow\quad
 u\bmod r^b\in H_{\ell,r^b}.
\end{equation}
\end{lem}

\begin{proof}
\textit{(i)} For odd $r$, the group $\U_{r^a}$ is cyclic of order
$n_a=r^{a-1}(r-1)$. In a cyclic group of
order $n$, the image of the $\ell$-th power map has order
$n/\gcd(\ell,n)$. Therefore
\[
    |H_{\ell,r^a}|
    =\frac{r^{a-1}(r-1)}{r^{\min\{t,a-1\}}g_r}
    =r^{a-b}k_r.
\]
Reduction commutes with taking powers, so
$\rho_{a,b}(H_{\ell,r^a})=H_{\ell,r^b}$ and
$H_{\ell,r^a}\subseteq\rho_{a,b}^{-1}(H_{\ell,r^b})$.
Since $b\le t+1$, the group on the right has order
\[
    |\ker\rho_{a,b}|\,|H_{\ell,r^b}|
    =r^{a-b}k_r=|H_{\ell,r^a}|.
\]
The inclusion is thus an equality. For $1\le c\le d\le t+1$,
reduction maps $H_{\ell,r^d}$ onto $H_{\ell,r^c}$, and both have
order $k_r$; hence it is an isomorphism.

\textit{(ii)} Since $\ell$ is odd, $v_2(\ell)=0$ and the power map
$u\mapsto u^\ell$ is an automorphism of the finite $2$-group
$\U_{2^a}$. Thus $b=1$ and $H_{\ell,2^a}=\U_{2^a}$.
\end{proof}
We retain the notation $M=N_\ell^*$ and $m=N/M$
introduced in \eqref{eq:intro-canonical}.
\begin{prop}[Canonical reduction of $F_{\ell,N}$]\label{prop:canonical-reduction}
We have
\begin{equation}\label{eq:quotient-reduction}
    \frac{F_{\ell,N}(x)}{x^N-1}
    =
    \frac{F_{\ell,M}(x)}{x^M-1}.
\end{equation}
\end{prop}

\begin{proof}
By \Cref{lem:local-image} and the Chinese remainder theorem,
$H_{\ell,N}$ is the full inverse image of $H_{\ell,M}$ under reduction
modulo $M$, and each element $b\in H_{\ell,M}$ has exactly $m$ lifts in
$H_{\ell,N}$, namely $b,b+M,\ldots,b+(m-1)M$. Hence
\[
F_{\ell,N}(x)
=
\left(1+x^M+\cdots+x^{(m-1)M}\right)F_{\ell,M}(x).
\]
We obtain the conclusion. 
\end{proof}

\begin{rem}[Relation to earlier reductions]\label{rem:earlier-reductions}
If $\gcd(\ell,N)=1$, then $b_r=1$ for every $r\mid N$, so
$M=\operatorname{rad}(N)$. In this case \Cref{prop:canonical-reduction},
read through \Cref{thm:graph-blowup}, is the case $R=\Z/N$ of
\cite[Theorem~2.3]{PodestaVidela2023Waring} combined with
\cite[Proposition~6.1]{PodestaVidela2026}. For $\ell=1$ one has
$M=\operatorname{rad}(N)$, and identity \eqref{eq:quotient-reduction} is
the squarefree reduction of \cite[Proposition~2.1]{chidambaram2023fekete}. If $\ell=p$ is prime, the
depth at $p$ is $\min\{v_p(N),2\}$, and the reduction at $p$ is the case
$R=\Z/p^a$ of \cite[Corollary~4.10]{TT}. The new point is the depth $v_r(\ell)+1$ for
an arbitrary odd $\ell$. Reduction to the residue field alone fails as
soon as $r\mid\ell$ and $r^2\mid N$: for instance $H_{3,9}=\{\pm1\}$ is not the inverse
image of $H_{3,3}=\{1,2\}$.
\end{rem}

In particular, the degree of $\Gamma_{\ell,N}$ is
$h_N=m\prod_{r\mid N,\ r\ \mathrm{odd}}k_r$.

\begin{rem}[Even exponents at $2$]\label{rem:even-ell}
The assumption that $\ell$ is odd is important at the prime $2$.
If $\ell$ is even, the $\ell$-th power map on $\U_{2^a}$ is no longer
an automorphism for $a\ge2$, and the simple reduction criterion above
must be modified.  For example, square membership modulo $8$ cannot be
determined from reduction modulo $4$: the units $1$ and $5$ agree
modulo $4$, but only $1$ is a square modulo $8$.

We therefore assume that $\ell$ is odd throughout the paper.  This
also ensures that $-1\in H_{\ell,N}$, so the associated Cayley graphs
are undirected.
\end{rem}
\begin{rem}[Reciprocity and real Fourier values]\label{rem:unified-reciprocity}
Since $\ell$ is odd, we have $-1\in H_{\ell,N}$. Hence the map $a\longmapsto N-a$ permutes $H_{\ell,N}$, and therefore $F_{\ell,N}(x)=x^N F_{\ell,N}(x^{-1}).$
Consequently, for every integer $a$,
\[
    F_{\ell,N}(\zeta_N^a)
    =
    F_{\ell,N}(\zeta_N^{-a})
    =
    \overline{F_{\ell,N}(\zeta_N^a)}.
\]
Thus $F_{\ell,N}(\zeta_N^a)$ is real.
\end{rem}
\section{Cyclotomic factors of \texorpdfstring{$F_{\ell,N}$}{F(ell,N)}}
\label{sec:cyclotomic}
\subsection{Cyclotomic factors from the canonical modulus}

\begin{lem}[Nonvanishing for unit exponents distinct modulo $r$]\label{lem:local-nonvanishing}
Let $r$ be an odd prime, let $c\ge1$, and let
$S\subseteq(\Z/r^c)^\times$ be a nonempty set whose elements have
pairwise distinct reductions modulo $r$. Then $\sum_{u\in S}\zeta_{r^c}^{u}\ne0.$ The same conclusion holds for $r=2$, $c=1$, and $S=\{1\}$.
\end{lem}

\begin{proof}
The case $(r,c,S)=(2,1,\{1\})$ is immediate. Let $r$ be odd.
If $c=1$, put $A(x)=\sum_{u\in S}x^u$. Were $A(\zeta_r)=0$,
its degree would force $A$ to be a scalar multiple of
$\Phi_r(x)=1+x+\cdots+x^{r-1}$. This is impossible: $A$ is nonzero
and has constant coefficient zero.

For $c\ge2$, set $K=\Q(\zeta_{r^c})$ and
$L=\Q(\zeta_{r^{c-1}})$. Since $[K:L]=r$,
$1,\zeta_{r^c},\ldots,\zeta_{r^c}^{r-1}$ form an $L$-basis.
Write $u=j_u+rq_u$ with $1\le j_u<r$. Then
\[
    \sum_{u\in S}\zeta_{r^c}^u
    =\sum_{u\in S}\zeta_{r^{c-1}}^{q_u}\zeta_{r^c}^{j_u}.
\]
The $j_u$ are distinct, so this is a linear combination of distinct
basis elements with nonzero coefficients. It cannot vanish.
\end{proof}

\begin{thm}[Nonvanishing at $\zeta_d$ for $d\mid M$]\label{thm:canonical-nonvanishing}
For every divisor $d$ of $M$,
\begin{equation}\label{eq:canonical-nonzero}
 F_{\ell,M}(\zeta_d)\ne0.
\end{equation}
Equivalently, $\Phi_d\nmid F_{\ell,M}$ for every divisor $d$ of  $M$. 
\end{thm}

\begin{proof}
Throughout the proof, we assume that $r$ and $s$ are prime numbers. Write $M=\prod_{r\mid M}r^{b_r}$ and
$d=\prod_{r\mid M}r^{c_r}$, where $0\le c_r\le b_r$.
Choose Chinese remainder idempotents $e_r$ satisfying
\[
    e_r\equiv1\pmod{r^{b_r}},
    \qquad e_r\equiv0\pmod{s^{b_s}}\quad(s\ne r).
\]
Every $u\in H_{\ell,M}$ has a unique expression
$u\equiv\sum_{r\mid M}e_ru_r\pmod M$ with
$u_r\in H_{\ell,r^{b_r}}$, and
$\zeta_d^u=\prod_{r\mid M}\zeta_d^{e_ru_r}$.
If $c_r=0$, then $d\mid e_r$. Otherwise write
$e_r=(d/r^{c_r})a_r$ modulo $d$, with
$a_r\in(\Z/r^{c_r})^\times$.

By \Cref{lem:local-image}, reduction identifies
$H_{\ell,r^{b_r}}$ with $H_{\ell,r^{c_r}}$ when $c_r>0$.
Consequently,
\[
    F_{\ell,M}(\zeta_d)
    =\prod_{r\mid M}\left(\sum_{u_r\in H_{\ell,r^{b_r}}}\zeta_d^{e_ru_r}\right)
    =\sigma_d\prod_{\substack{r\mid M\ \mathrm{odd}\\c_r=0}}k_r
      \prod_{\substack{r\mid M\ \mathrm{odd}\\c_r>0}}
      \left(\sum_{u\in H_{\ell,r^{c_r}}}
                    \zeta_{r^{c_r}}^{a_ru}\right),
\]
where $\sigma_d=-1$ if $2\mid d$ and $\sigma_d=1$ otherwise. Indeed, if
$2\mid M$, then $H_{\ell,2}=\{1\}$, and the factor at $2$ is
$\zeta_d^{e_2}$, which equals $-1$ if $2\mid d$ and $1$ otherwise. For
odd $r$, the elements in each inner sum have distinct reductions modulo
$r$, so \Cref{lem:local-nonvanishing} applies. Every factor is therefore
nonzero.
\end{proof}

\begin{cor}[Nonsingularity of the canonical adjacency matrix]\label{cor:canonical-fourier-nonvanishing}
For every integer $a$, $F_{\ell,M}(\zeta_{M}^{\,a})\ne0$. Equivalently, none of the eigenvalues of
$\Gamma_{\ell,M}$ is zero.
\end{cor}

\begin{proof}
The root $\zeta_M^a$ has order $d=M/\gcd(a,M)$, which divides $M$. Then $\zeta_M^a$ is a root of $\Phi_d$. The conclusion follows directly from \Cref{thm:canonical-nonvanishing}.
\end{proof}

\begin{thm}[Cyclotomic factors of order dividing $N$]\label{thm:cyclotomic-criterion}
Let $d\mid N$.  Then
\begin{equation}\label{eq:cyclotomic-criterion}
 F_{\ell,N}(\zeta_d)=0
 \quad\Longleftrightarrow\quad
 d\nmid M.
\end{equation}
Equivalently, $\Phi_d\mid F_{\ell,N}$ if and only if $d\nmid M$.
\end{thm}

\begin{proof}
By \Cref{prop:canonical-reduction},
\[
 F_{\ell,N}(x)=G_{m,M}(x)F_{\ell,M}(x),
 \qquad
 G_{m,M}(x)=\frac{x^N-1}{x^M-1}
 =1+x^M+\cdots+x^{(m-1)M}.
\]

If $d\mid M$, then $G_{m,M}(\zeta_d)=m$, and the second factor is
nonzero by \Cref{thm:canonical-nonvanishing}.

If $d\nmid M$, then
$\zeta_d^N=1$ but $\zeta_d^M\ne1$, so
$G_{m,M}(\zeta_d)=(\zeta_d^N-1)/(\zeta_d^M-1)=0$. Moreover, in this case, $\Phi_d\parallel G_{m,M}.$
\end{proof}

\subsection{Order bounds and multiplicities}

\begin{prop}[Odd multiplicity of $x+1$ for odd $N$]\label{prop:x-plus-one-odd-multiplicity}
$\Phi_2\mid F_{\ell,N}$ if and only if $N$ is odd, and its multiplicity,
when positive, is always odd.
\end{prop}

\begin{proof}
Suppose first that $N$ is even. Since every element
of $H_{\ell,N}$ is a unit modulo $N$, all its
representatives are odd. Consequently,
$F_{\ell,N}(-1)=\sum_{a\in H_{\ell,N}}(-1)^a=-|H_{\ell,N}|\ne 0$. Thus $v_{\Phi_2}(F_{\ell,N})=0$.

Now suppose that $N$ is odd. Since $\ell$ is odd,
we have $-1=(-1)^\ell\in H_{\ell,N}$. Hence
multiplication by $-1$ permutes $H_{\ell,N}$,
and therefore
\begin{equation}\label{eq:x-plus-one-reciprocity}
F_{\ell,N}(x)
=x^N F_{\ell,N}(x^{-1}).
\end{equation}
Evaluating at $x=-1$ and using the fact that
$N$ is odd, we obtain
$F_{\ell,N}(-1)=(-1)^N F_{\ell,N}(-1)=-F_{\ell,N}(-1)$. Thus $F_{\ell,N}(-1)=0$, so $\Phi_2\mid F_{\ell,N}$.

Let $s=v_{\Phi_2}(F_{\ell,N})$. We may write
$F_{\ell,N}(x)=(x+1)^s G(x)$, where $G\in\mathbb Z[x]$ and $G(-1)\ne 0$.
Substituting this factorization into
\eqref{eq:x-plus-one-reciprocity} gives
\[
(x+1)^sG(x)
=x^N(x^{-1}+1)^sG(x^{-1})
=x^{N-s}(x+1)^sG(x^{-1}).
\]
Cancelling $(x+1)^s$, we obtain
$G(x)=x^{N-s}G(x^{-1})$. Evaluating at $x=-1$ yields
$G(-1)=(-1)^{N-s}G(-1)$. Since $G(-1)\ne 0$, it follows that
$(-1)^{N-s}=1$, so $N-s$ is even.
As $N$ is odd, $s$ must be odd.
This completes the proof.
\end{proof}

\begin{thm}[A sharp upper bound on cyclotomic orders]
\label{thm:cyclotomic-order-bound}
Let $N\ge3$.
If $\Phi_d\mid F_{\ell,N}$, then
\begin{equation}\label{eq:cyclotomic-order-bound}
    2\le d\le 2N-h_N-2.
\end{equation}
Moreover, equality $d=2N-h_N-2$ is possible if and only if
\[
    H_{\ell,N}
    =\{1,2,\ldots,h_N/2\}\cup
      \{N-h_N/2,\ldots,N-2,N-1\}.
\]
\end{thm}

\begin{proof}
Since $\ell$ is odd, $-1\in H_{\ell,N}$. Because $N\ge3$,
no unit is fixed by negation modulo $N$. Thus $h_N=2s$ for
some $s\ge1$, and we may write
\[
    H_{\ell,N}
    =\{a_1,\ldots,a_s,N-a_s,\ldots,N-a_1\},
    \qquad 1=a_1<a_2<\cdots<a_s<N/2.
\]
In particular, $a_j\ge j$ for every $1\le j\le s$.
For $d\ge N-1$, put $t=\pi/d$ and $\zeta=\zeta_d$.
Pairing opposite exponents gives
\begin{equation}\label{eq:cyclotomic-cosine-pairing}
    F_{\ell,N}(\zeta)
    =2e^{iNt}\sum_{j=1}^s\cos((N-2a_j)t).
\end{equation}
Since $0<(N-2a_j)t\le(N-2j)t<\pi$, the cosine is
strictly decreasing on the relevant interval. Consequently,
\begin{align*}
    \sum_{j=1}^s\cos((N-2a_j)t)
    &\ge\sum_{j=1}^s\cos((N-2j)t)\\
    &=\frac{\sin(st)}{\sin t}\cos((N-s-1)t).
\end{align*}
Now $h_N\le N-1$, so $2N-h_N-2\ge N-1$.
If $d>2N-h_N-2=2(N-s-1)$, then $d\ge N-1$,
$0<st<\pi$, and $0<(N-s-1)t<\pi/2$.
Hence the last displayed expression is strictly positive, proving
$F_{\ell,N}(\zeta_d)\ne0$.
As $F_{\ell,N}(1)=h_N>0$, this proves the bound.

Finally, let $d=2N-h_N-2$. The right-hand side of the inequality
above vanishes. Since cosine is strictly decreasing on the interval
under consideration, equality of the sums holds precisely when
$a_j=j$ for every $j$. In this case
$F_{\ell,N}(\zeta_d)=0$, and otherwise the sum is positive.
This proves the equality statement.
\end{proof}

The bound is attained, for instance, whenever $H_{\ell,N}=\{\pm1\}$
(e.g.\ $\ell=3$ and $N=7$ or $9$): then
$F_{\ell,N}(x)=x(1+x^{N-2})$ is divisible by $\Phi_{2N-4}$, and
$2N-4=2N-h_N-2$.

By \Cref{prop:canonical-reduction}, the exact effect of canonical
reduction on cyclotomic multiplicities is given by
\begin{equation}\label{eq:canonical-cyclotomic-multiplicities}
    v_{\Phi_d}(F_{\ell,N})
    =v_{\Phi_d}(F_{\ell,M})
     +\mathbf{1}_{d\mid N}-\mathbf{1}_{d\mid M}
    \qquad (d\ge2).
\end{equation}

\begin{prop}[Cyclotomic factors of order $d>D_M$]
\label{prop:high-order-cyclotomic-rigidity}
Let $N\ge2$ and put $M=N_\ell^*$ and $D_M=2M-h_M-2$. Then for every integer $d>D_M$,
\begin{equation}\label{eq:high-order-cyclotomic-rigidity}
    v_{\Phi_d}(F_{\ell,N})
    =\begin{cases}
       1,&d\mid N\ \text{and}\ d\nmid M,\\
       0,&\text{otherwise}.
     \end{cases}
\end{equation}
\end{prop}

\begin{proof}
Suppose first that $M\ge3$. By
\Cref{thm:cyclotomic-order-bound},
$v_{\Phi_d}(F_{\ell,M})=0$ whenever $d>D_M$.
The assertion now follows from
\eqref{eq:canonical-cyclotomic-multiplicities}.
If $M=2$, then $F_{\ell,2}(x)=x$ and $h_M=1$, so $D_M=1$.
Thus $v_{\Phi_d}(F_{\ell,M})=0$ for every $d>D_M$,
and the same argument applies.
\end{proof}

\begin{rem}[The threshold for factors of $F_{\ell,M}$]
The proposition determines all cyclotomic factors of order $d>D_M$
of $F_{\ell,N}$, including their multiplicities. In particular,
the only possible factors in this range are simple factors forced by
lifting from $M$ to $N$. Cyclotomic factors of $F_{\ell,M}$
with $d\nmid M$ may still occur at orders $d\le D_M$.
\end{rem}

\begin{expl}[A triple factor $\Phi_4$ in $F_{5,100}$]
The cyclotomic roots in Theorem~\ref{thm:cyclotomic-criterion}
need not be simple. For example, let $\ell=5$ and $N=100$. Then
$b_2=1$ and $b_5=\min\{2,v_5(5)+1\}=2$, so $M=N_5^*=50$, and $4\mid N$
but $4\nmid M$. Here $H_{5,50}=\{1,7,43,49\}$ has index $5$ in
$\U_{50}$, so $F_{5,50}$ is not a principal Fekete polynomial. By
Theorem~\ref{thm:cyclotomic-criterion}, $\Phi_4\mid F_{5,100}$. Moreover,
\[
    F_{5,50}(x)=x\,\Phi_4(x)^2\Phi_{12}(x)^2\Phi_{28}(x)\Phi_{84}(x),
    \qquad
    \frac{x^{100}-1}{x^{50}-1}=x^{50}+1=\Phi_4(x)\Phi_{20}(x)\Phi_{100}(x),
\]
so that
\[
    F_{5,100}(x)
    =x\,\Phi_4(x)^3\Phi_{12}(x)^2\Phi_{20}(x)\Phi_{28}(x)\Phi_{84}(x)\Phi_{100}(x).
\]
Two of the three copies of $\Phi_4$ come from $F_{5,50}$ and one from the
quotient. Since $v_2(h_{50})=v_2(4)=2$, the bound of
\Cref{prop:prime-power-multiplicity-bound} below is attained. For
$\ell=3$ and $N=20$ one finds the same pattern,
$F_{3,20}=x\Phi_4^3\Phi_{12}\Phi_{20}$, but there cubing permutes
$\U_{20}$, so $F_{3,20}=F_{1,20}$ is a principal Fekete polynomial
\cite{chidambaram2023fekete}.
\end{expl}

The following proposition bounds the multiplicities of the
prime-power cyclotomic factors arising from canonical reduction.

\begin{prop}[Multiplicity bounds at prime-power orders]\label{prop:prime-power-multiplicity-bound}
Let $p$ be a prime and let $c\ge1$ satisfy $p^c\mid N$ and $p^c\nmid M$.
Then
\begin{equation}\label{eq:prime-power-multiplicity-bound}
    1\le v_{\Phi_{p^c}}(F_{\ell,N})
    \le 1+v_p\bigl(h_M\bigr).
\end{equation}
\end{prop}

\begin{proof}
By \Cref{prop:canonical-reduction},
\[
    F_{\ell,N}(x)=G_{m,M}(x)F_{\ell,M}(x),
    \qquad G_{m,M}(x)=\frac{x^N-1}{x^M-1}.
\]
We know that $\Phi_{p^c}\parallel G_{m,M}$.

Let $s\ge0$ be the multiplicity of $\Phi_{p^c}$ in $F_{\ell,M}$. Suppose that
$F_{\ell,M}(x)=\Phi_{p^c}(x)^s A(x)$ with $0\ne A\in\Z[x]$. We have
$v_{\Phi_{p^c}}(F_{\ell,N})=1+s$. The identity
$\Phi_{p^c}(x)=\sum_{j=0}^{p-1}x^{jp^{c-1}}$
gives $\Phi_{p^c}(1)=p$. Evaluating the factorization at $x=1$
yields $h_M=F_{\ell,M}(1)=p^s A(1)$. Thus $p^s\mid h_M$, so
$s\le v_p(h_M)$. The proof is complete.
\end{proof}

\begin{cor}[A congruence test for simplicity at prime-power orders]\label{cor:simple-prime-power}
Let $p\mid N$ be a prime and put $t=v_p(\ell)$. Suppose that
$q\not\equiv1\pmod{p^{t+1}}$ for every prime $q\mid M$.
Then, for every integer $c\ge1$ satisfying $p^c\mid N$ and $p^c\nmid M$,
we have $\Phi_{p^c}\parallel F_{\ell,N}(x)$.
\end{cor}

\begin{proof}
By \Cref{prop:prime-power-multiplicity-bound}, it suffices to show
that $v_p(h_M)=0$. All sums and products indexed by
$q\mid M$ in this proof run over the distinct prime divisors of $M$.
Write $M=\prod_{q\mid M}q^{b_q}$. The Chinese remainder theorem
gives $H_{\ell,M}\cong\prod_{q\mid M}H_{\ell,q^{b_q}}$. For odd $q$, the group $(\Z/q^{b_q})^\times$ is cyclic of order
$q^{b_q-1}(q-1)$, and hence
\[
    |H_{\ell,q^{b_q}}|
    =\frac{q^{b_q-1}(q-1)}
    {\gcd\bigl(\ell,q^{b_q-1}(q-1)\bigr)}
    =\frac{q-1}{\gcd(\ell,q-1)}.
\]
The last equality uses $b_q-1\le v_q(\ell)$. If $2\mid M$, then $b_2=1$ because $\ell$ is odd;
the corresponding factor is $1$, in agreement with the same formula.
Therefore
\begin{equation}\label{eq:canonical-power-image-cardinality}
    h_M
    =\prod_{q\mid M}\frac{q-1}{\gcd(\ell,q-1)}.
\end{equation}
It follows that
\begin{align*}
    v_p\bigl(h_M\bigr)
    &=\sum_{q\mid M}
      \left(v_p(q-1)-\min\{t,v_p(q-1)\}\right)\\
    &=\sum_{q\mid M}\max\{v_p(q-1)-t,0\}.
\end{align*}
By assumption, $p^{t+1}\nmid q-1$ for every prime $q\mid M$,
so $v_p(q-1)\le t$ for each such $q$. Thus every summand vanishes,
and $v_p(h_M)=0$, as required.
\end{proof}

The same computation shows that the hypothesis of
\Cref{cor:simple-prime-power} is equivalent to $p\nmid h_M$; it is a
sufficient condition for simplicity.

For prime-power moduli, the congruence condition in
\Cref{cor:simple-prime-power} is automatic. We obtain the following corollary.

\begin{cor}[Simple roots of unity beyond the canonical depth]\label{prop:prime-power-simple-roots}
Let $r$ be an odd prime and put $t=v_r(\ell)$. If $t+2\le j\le n$, then every primitive $r^j$-th root of unity is a simple root of
$F_{\ell,r^n}(x)$.
\end{cor}

\begin{proof}
Here $N=r^n$ and $M=r^{t+1}$, whose only prime divisor $r$ satisfies
$r\not\equiv1\pmod{r^{t+1}}$. Apply \Cref{cor:simple-prime-power} with
$p=r$ and $c=j$.
\end{proof}
\section{Canonical Gaussian-period towers}
\label{sec:periods}

Let $r$ be an odd prime and write $t=v_r(\ell)$, $g=g_r$ and $k=k_r$.
For $1\le c\le t+1$, put $G_c=(\Z/r^c)^\times=\U_{r^c}$ and
$H_c=H_{\ell,r^c}$. By \Cref{lem:local-image}, $|H_c|=k$ and
reduction identifies $H_c$ with $H_{\ell,r}$. If $\gamma_c$
generates $G_c$, then $H_c=\langle\gamma_c^{\nu_c}\rangle$ with $\nu_c=r^{c-1}g$,
since $\gcd(\ell,r^{c-1}(r-1))=\nu_c$. With $r$ fixed we abbreviate
$\nu_{r,c}=r^{c-1}g_r$ to $\nu_c$ and $\eta_{r,c,j}$ to $\eta_{c,j}$.
The period attached to the coset $\gamma_c^jH_c$ is
\begin{equation}\label{eq:periods}
    \eta_{r,c,j}
    =\sum_{u\in H_c}\zeta_{r^c}^{\gamma_c^ju}
    =\sum_{a\in\gamma_c^jH_c}\zeta_{r^c}^a,
    \qquad 0\le j<\nu_c.
\end{equation}
Here $r^c$ is the conductor of the additive character in the sum.
The associated period polynomial is
\begin{equation}\label{eq:period-polynomial}
    \Psi_{r,c,\ell}(x)=\prod_{j=0}^{\nu_c-1}(x-\eta_{c,j}).
\end{equation}
The periods are real by \Cref{rem:unified-reciprocity}. The Galois
group $\Gal(\Q(\zeta_{r^c})/\Q)\simeq G_c$ permutes them through
its action on the cosets of $H_c$. Thus $\Psi_{r,c,\ell}\in\Q[x]$;
since its roots are algebraic integers, it lies in $\Z[x]$.
Distinctness of the periods will follow from the next theorem.

\begin{thm}[Eisenstein shifts of canonical period polynomials]\label{thm:Eisenstein}
For $1\le c\le v_r(\ell)+1$, the polynomial
$\Psi_{r,c,\ell}(x+k)$ is Eisenstein at $r$. Consequently,
$\Psi_{r,c,\ell}$ is the common minimal polynomial over $\Q$ of the
periods $\eta_{c,j}$, $0\le j<\nu_c$, which are pairwise distinct.
\end{thm}

\begin{proof}
Put $\zeta=\zeta_{r^c}$, $\pi=\zeta-1$, and $K=\Q(\zeta)$.
The prime-power cyclotomic ramification formula
\cite[proof of Proposition~2.1, p.~9]{Washington1997} gives
$r\mathcal O_K=(\pi)^{\varphi(r^c)}$. Thus $\mathfrak{p}=(\pi)$ is the unique prime of $K$ above $r$.
Let $v_{\mathfrak{p}}:K^\times\to\Z$ be its discrete valuation, normalized by
$v_{\mathfrak{p}}(\pi)=1$, and extend it by $v_{\mathfrak{p}}(0)=+\infty$.
If $\alpha=\pi^m u$ with
$u\in\mathcal O_{K,\mathfrak{p}}^{\times}$, then $v_{\mathfrak{p}}(\alpha)=m$.
In particular,
$v_{\mathfrak{p}}(r)=\varphi(r^c)=r^{c-1}(r-1)$.

\textit{Divisibility of the coefficients.} Set
$\alpha_i=\eta_{c,i}-k$. Since $\zeta\equiv1\pmod{\mathfrak{p}}$,
all $\alpha_i$ lie in $\mathfrak{p}$, and
\[
    \Psi_{r,c,\ell}(x+k)=\prod_{i=0}^{\nu_c-1}(x-\alpha_i)
    \equiv x^{\nu_c}\pmod{\mathfrak{p}}.
\]
The polynomial has integer coefficients and
$\mathfrak{p}\cap\Z=(r)$, so every nonleading coefficient is
divisible by $r$.

\textit{The valuation of a translated period.} We prove
\begin{equation}\label{eq:period-valuation}
    v_{\mathfrak{p}}(\eta_{c,0}-k)=k.
\end{equation}
For $1\le j\le r^c-1$, put $A_j=\sum_{u\in H_c}\binom uj$.
The binomial expansion gives
\begin{equation}\label{eq:binomial-expansion}
    \eta_{c,0}-k=\sum_{j=1}^{r^c-1}A_j\pi^j.
\end{equation}
Reduction modulo $r$ identifies $H_c$ with a subgroup
$\overline H\le\F_r^\times$ of order $k$. Hence, in $\F_r$,
\[
    \sum_{\bar u\in\overline H}\bar u^e
    =\begin{cases}
        0,&k\nmid e,\\
        k,&k\mid e.
      \end{cases}
\]
For $1\le j<k\le r-1$, the polynomial $\binom Tj$ modulo $r$
has zero constant term and degree $j<k$, so the displayed power sums
give $A_j\equiv0\pmod r$. At $j=k$, only the leading term
$T^k/k!$ survives, giving $A_k\equiv k/k!=1/(k-1)!\not\equiv0\pmod r$.
Therefore
\[
\begin{aligned}
    v_{\mathfrak{p}}(A_j\pi^j)&\ge\varphi(r^c)+j>k &&(1\le j<k),\\
    v_{\mathfrak{p}}(A_k\pi^k)&=k,\\
    v_{\mathfrak{p}}(A_j\pi^j)&\ge j>k &&(j>k).
\end{aligned}
\]
The term $A_k\pi^k$ is the unique term of least valuation in
\eqref{eq:binomial-expansion}, proving \eqref{eq:period-valuation}.

\textit{The constant coefficient.} Each $\alpha_i$ is a Galois
conjugate of $\alpha_0$. Every automorphism preserves the unique
prime $\mathfrak{p}$, so $v_{\mathfrak{p}}(\alpha_i)=k$. If $C$ is the constant
coefficient of $\Psi_{r,c,\ell}(x+k)$, then
\[
    v_{\mathfrak{p}}(C)=\sum_{i=0}^{\nu_c-1}v_{\mathfrak{p}}(\alpha_i)
    =\nu_ck=r^{c-1}(r-1)=v_{\mathfrak{p}}(r).
\]
Thus $r\mid C$ but $r^2\nmid C$, proving the Eisenstein property.
Irreducibility follows, and characteristic zero implies that the roots
are distinct. Hence this is the common minimal polynomial of the
periods.
\end{proof}

\begin{rem}[Uniformizers for Heilbronn-type periods modulo $r^2$]
When $\ell=r$ and $c=2$, one has $g=1$, $k=r-1$, and $\nu_c=r$.
Thus \Cref{thm:Eisenstein} recovers the degree-$r$ Eisenstein phenomenon
for the Heilbronn-type periods attached to $H_{r,r^2}$: in the period
field of degree $r$, in which $r$ is totally ramified,
$\eta_{2,0}-(r-1)$ is a uniformizer at the prime above $r$. Since $r$
has valuation $r>1$ there, $\eta_{2,0}+1=(\eta_{2,0}-(r-1))+r$ is a
uniformizer as well. In $\Q(\zeta_{r^2})$ itself both elements have
valuation $r-1$ by \eqref{eq:period-valuation}.
\end{rem}

\section{Canonical spectra}
\label{sec:spectrum}

\begin{definition}[Balanced graph blow-up]
Let $X$ be a finite simple graph and $b\ge1$. Its balanced
$b$-blow-up, denoted by $X^{(b)}$, has vertex set $V(X)\times[b]$,
where $[b]=\{1,\ldots,b\}$, and adjacency
\[
    (u,i)\sim(v,j)\quad\Longleftrightarrow\quad u\sim v\text{ in }X.
\]
Thus every vertex is replaced by an independent set of size $b$,
and every edge by a complete bipartite graph between the corresponding
sets. The word \emph{balanced} refers to the common size $b$.
\end{definition}

If $A(X)=(a_{uv})$ denotes the adjacency matrix of $X$, then
\[
    A(X^{(b)})
    =
    A(X)\otimes J_b
    =
    \bigl(a_{uv}J_b\bigr)_{u,v\in V(X)},
\]
where $\otimes$ denotes the Kronecker product of matrices and $J_b$ is
the $b\times b$ all-ones matrix.

Part~\textit{(ii)} of the next theorem is the case $R=\Z/M$ of
\cite[Proposition~6.1]{PodestaVidela2026}, and part~\textit{(i)} extends
the reductions recalled in \Cref{rem:earlier-reductions}; we include the
short proofs for completeness.

\begin{thm}[Blow-up and tensor product decompositions]\label{thm:graph-blowup}
Write $M=\prod_{r\mid N}r^{b_r}$ as in \eqref{eq:intro-canonical}. Then
\begin{enumerate}
\item[(i)]
\begin{equation}\label{eq:graph-blowup}
 \Gamma_{\ell,N}\simeq\Gamma_{\ell,M}^{(m)}.
\end{equation}
\item[(ii)]
\begin{equation}\label{eq:tensor-graph}
 \Gamma_{\ell,M}\simeq
 \bigotimes_{\substack{r\in\PP\\ r\mid N}}
 \Gamma_{\ell,r^{b_r}},
\end{equation}
where $\otimes$ denotes the tensor product of graphs.
\end{enumerate}
\end{thm}

\begin{proof}
\textit{(i)} Let $\pi:\Z/N\to\Z/M$ be reduction. Every fiber has
size $m$, and canonical reduction gives $x-y\in H_{\ell,N}$ if and only if
$\pi(x)-\pi(y)\in H_{\ell,M}$. Each fiber is independent because $0\notin H_{\ell,M}$. Between two
different fibers, all edges are present precisely when their images
are adjacent in $\Gamma_{\ell,M}$. This is the balanced $m$-blow-up.

\textit{(ii)} The Chinese remainder theorem identifies
$\Z/M\simeq\prod_{r\mid M}\Z/r^{b_r}$ and
$H_{\ell,M}\simeq\prod_{r\mid M}H_{\ell,r^{b_r}}$. Adjacency holds exactly when it holds in every coordinate, which is
the tensor-product rule.
\end{proof}

For a multiset $\Lambda$, write $\Lambda^{[k]}$ when every element is
repeated $k$ times.  For an odd prime $r$ and
$1\le c\le v_r(\ell)+1$, let
$\mathcal P_{r,c,\ell}=\{\eta_{r,c,j}:0\le j<\nu_{r,c}\}$.

\begin{thm}[Local spectra and the spectrum of $\Gamma_{\ell,N}$]
\label{thm:complete-spectrum}
The following statements hold.
\begin{enumerate}
\item[(i)] Let $r$ be an odd prime and
$1\le b\le v_r(\ell)+1$.  With $g,k,\nu_c$ as in \Cref{sec:periods},
\begin{equation}\label{eq:local-spectrum}
 \Spec(\Gamma_{\ell,r^b})
 =\{k\}^{[1]}
 \sqcup\bigsqcup_{c=1}^{b}
 \mathcal P_{r,c,\ell}^{[k]}.
\end{equation}
For $r=2$, one has $\Spec(\Gamma_{\ell,2})=\multiset{1,-1}$.

\item[(ii)] If $M=\prod_{r\mid N}r^{b_r}$, then
\begin{equation}\label{eq:tensor-spectrum}
 \Spec(\Gamma_{\ell,M})
 =\prod_{\substack{r\in\PP\\ r\mid N}}\Spec(\Gamma_{\ell,r^{b_r}})
\end{equation}
as multisets. Each tuple of local eigenvalues contributes the product
of its local multiplicities. When several tuples yield the same
eigenvalue, their contributions are added.

\item[(iii)] For arbitrary $N$,
\begin{equation}\label{eq:blowup-spectrum}
 \Spec(\Gamma_{\ell,N})
 =m\Spec(\Gamma_{\ell,M})
 \sqcup\{0\}^{[N-M]}.
\end{equation}
In particular, $0$ is an eigenvalue of $\Gamma_{\ell,N}$ exactly when
$m>1$, in which case its multiplicity is $N-M$.
\end{enumerate}
\end{thm}

\begin{proof}
\textit{(i)} The additive character indexed by $a\in\Z/r^b$ gives
$\lambda_a=\sum_{u\in H_{\ell,r^b}}\zeta_{r^b}^{au}$. For $a=0$, this is $k$. Otherwise put $c=b-v_r(a)$ and write
$a=r^{b-c}w$ with $w\in(\Z/r^c)^\times$.
Reduction identifies $H_{\ell,r^b}$ with $H_{\ell,r^c}$, so
$\lambda_a=\sum_{u\in H_{\ell,r^c}}\zeta_{r^c}^{wu}$. This depends only on $wH_{\ell,r^c}$. At conductor $r^c$, the
$\nu_c$ distinct periods therefore occur $k$ times each. The count
$1+\sum_{c=1}^bk\nu_c=1+\sum_{c=1}^b\varphi(r^c)=r^b$ accounts for every eigenvalue. The factor at $r=2$ is $K_2$.

\textit{(ii)} By \Cref{thm:graph-blowup}, the global adjacency matrix
is the Kronecker product of the local matrices. Its eigenvalues are
products of local eigenvalues, with multiplicities multiplied.

\textit{(iii)} The blow-up matrix is
$A(\Gamma_{\ell,M})\otimes J_m$. Since $J_m$ has eigenvalues $m$
once and $0$ with multiplicity $m-1$, its spectrum is
$m\Spec(\Gamma_{\ell,M})\sqcup\{0\}^{[M(m-1)]}$. No canonical eigenvalue vanishes by
\Cref{cor:canonical-fourier-nonvanishing}, so the multiplicity of
zero is exactly $M(m-1)=N-M$.
\end{proof}

In \eqref{eq:local-spectrum} the sets $\mathcal P_{r,c,\ell}$,
$1\le c\le b$, are pairwise disjoint and do not contain $k$: periods of
different levels have different degrees by \Cref{thm:Eisenstein}, and a
rational period occurs only for $g=1$ and $c=1$, where it equals $-1$
(\Cref{lem:rational-proportionality}).

\begin{rem}[Known special cases]\label{rem:known-spectra}
At prime level, $\Gamma_{\ell,r}$ is the generalized Paley graph
$\Gamma(g_r,r)$, and part~\textit{(i)} with $b=1$ is its classical
spectrum in terms of Gaussian periods; see
\cite{PodestaVidela2025Spectral}. For $\ell=1$ one has $M=\operatorname{rad}(N)$
and $H_{1,r}=\U_r$, so the local spectra are $\{r-1\}\sqcup\{-1\}^{[r-1]}$,
and \Cref{thm:complete-spectrum} recovers the spectrum of the unitary
Cayley graph \cite{klotz2007some,LiuZhou2012}. The levels $c\ge2$ at
primes dividing $\ell$ do not occur in these cases.
\end{rem}

\begin{rem}[Adjacency rank and nullity]\label{rem:rank-nullity}
By \Cref{thm:complete-spectrum}\textit{(iii)},
$\rank A(\Gamma_{\ell,N})=M$ and $\nullity A(\Gamma_{\ell,N})=N-M$. Thus the canonical modulus equals the adjacency rank, and
$A(\Gamma_{\ell,M})$ is nonsingular.
\end{rem}

\section{Rational proportionality and spectral collisions}
\label{sec:collisions}

By \Cref{thm:complete-spectrum}, the eigenvalues of
$\Gamma_{\ell,M}$ are products of local eigenvalues. We determine
when two choices of local eigenvalues give the same product. Write
\begin{equation}\label{eq:global-prime-decomp}
 M=2^\varepsilon\prod_{i=1}^t r_i^{b_i},
 \qquad \varepsilon\in\{0,1\},
 \qquad b_i=b_{r_i},\quad g_i=g_{r_i},\quad k_i=k_{r_i},
\end{equation}
where $r_1,\ldots,r_t$ are the distinct odd primes dividing $M$.
We use the same notation in \Cref{sec:multiplicities}. Empty products
equal $1$, so the formulas include $M=2$, for which $t=0$.
For each $i$, write
$\mathcal P_i=\bigcup_{c=1}^{b_i}\mathcal P_{r_i,c,\ell}$ and $\mathcal S_i=\{k_i\}\cup\mathcal P_i$.
Thus $\mathcal P_i$ consists of the Gaussian periods at $r_i$, and
$\mathcal S_i$ is the set of distinct local eigenvalues. They are all
nonzero by \Cref{cor:canonical-fourier-nonvanishing}.
The factor at $2$ contributes a sign in
$\Sigma_0=\{1\}$ or $\Sigma_1=\{1,-1\}$ according as
$\varepsilon=0$ or $1$.

\begin{lem}[Rational proportionality of local eigenvalues]
\label{lem:rational-proportionality}
For $\alpha,\beta\in\mathcal S_i$, write $\alpha\sim\beta$ if
$\alpha/\beta\in\Q^\times$. If $g_i>1$, all classes are singletons.
If $g_i=1$, the only class with more than one element is $\{k_i,-1\}$.
\end{lem}

\begin{proof}
Suppose $\eta_{r_i,c,j}=u\eta_{r_i,d,h}$ with $u\in\Q^\times$.
The two periods generate the same field over $\Q$. By
\Cref{thm:Eisenstein} their degrees are $g_i r_i^{c-1}$ and
$g_i r_i^{d-1}$, respectively, so $c=d$. Let $\mathcal O$ be the
Galois orbit of either period. Multiplication by $u$ commutes with
every Galois automorphism, so $u\mathcal O=\mathcal O$. Taking
the product of the nonzero elements of this orbit gives
$u^{|\mathcal O|}=1$. Since $g_i$ divides the odd integer $\ell$,
$|\mathcal O|=g_i r_i^{c-1}$ is odd. Hence $u=1$, and the distinctness
in \Cref{thm:Eisenstein} gives $j=h$.

A period can be proportional to the rational eigenvalue $k_i$ precisely
when it is rational. Its degree is $1$ precisely when $g_i=1$ and
$c=1$. In that case $H_{\ell,r_i}=\U_{r_i}$, so the period is
$\sum_{a=1}^{r_i-1}\zeta_{r_i}^{a}=-1$. This gives the asserted class.
\end{proof}

\begin{lem}[Rational products in cyclotomic fields of coprime conductors]
\label{lem:independent-fields}
For each $i$, let $\gamma_i\in\Q(\zeta_{r_i^{b_i}})^\times$.
If $\prod_{i=1}^t\gamma_i\in\Q^\times$, then every
$\gamma_i$ belongs to $\Q^\times$.
\end{lem}

\begin{proof}
Put $L_i=\Q(\zeta_{r_i^{b_i}})$ and $D=\prod_i r_i^{b_i}$.
By the Chinese remainder theorem, any automorphism of $L_i/\Q$
extends to $\Q(\zeta_D)$ while fixing all $L_j$ with $j\ne i$.
Indeed, choose a unit modulo $D$ with the prescribed residue modulo
$r_i^{b_i}$ and residue $1$ modulo $r_j^{b_j}$ for every $j\ne i$.
The extension fixes $\prod_j\gamma_j$ and all factors other than
$\gamma_i$. Cancelling their nonzero product shows that it fixes
$\gamma_i$. Thus $\gamma_i\in\Q^\times$.
\end{proof}

For any subset $A\subseteq\{1,\ldots,t\}$ put
$k_A=\prod_{i\in A}k_i$, with $k_\varnothing=1$. Put
$I=\{i:g_i=1\}$ and $J=\{1,\ldots,t\}\setminus I$, and for $A\subseteq T\subseteq I$ put $z_T(A)=(-1)^{|T|-|A|}k_A$, the
product of the choices $k_i$ on $A$ and $-1$ on $T\setminus A$.
\begin{thm}[Exact collision criterion]
\label{thm:spectral-collisions}
Let $\alpha_i,\beta_i\in\mathcal S_i$ and
$\sigma,\tau\in\Sigma_\varepsilon$. Put
$U=\{i:(\alpha_i,\beta_i)=(k_i,-1)\}$ and $V=\{i:(\alpha_i,\beta_i)=(-1,k_i)\}$.
Then $\sigma\prod_i\alpha_i=\tau\prod_i\beta_i$ if and only if
\begin{equation}\label{eq:collision-criterion}
 \alpha_i=\beta_i\quad(i\notin U\cup V),\qquad
 k_U=k_V,\qquad \sigma\tau=(-1)^{|U|+|V|}.
\end{equation}
A change at an odd prime is possible only at an index with $g_i=1$.
\end{thm}

\begin{proof}
If the products are equal, then
$\prod_i(\alpha_i/\beta_i)=\tau/\sigma\in\Q^\times$.
By \Cref{lem:independent-fields}, every ratio is rational.
\Cref{lem:rational-proportionality} now gives equality of the local
choices outside $U\cup V$ and $g_i=1$ on $U\cup V$.
After cancelling the equal factors, the ratio of the two signed products
is $\sigma\tau(-1)^{|U|+|V|}k_U/k_V$. Since $k_U,k_V>0$, this ratio
equals $1$ precisely under the stated product and sign conditions.
The same calculation proves sufficiency.
\end{proof}

\begin{expl}[Nontrivial spectral collisions]\label{ex:collisions}
By \Cref{thm:spectral-collisions}, a collision that is not forced by the
unitary case needs disjoint sets $U,V\subseteq I$ with
$\prod_{i\in U}(r_i-1)=\prod_{i\in V}(r_i-1)$, together with a source of
irrational periods, so that $H_{\ell,M}\ne\U_M$: an index $j$ with
$g_j>1$, or a level $b_i\ge2$ at a prime $r_i\mid\ell$. The local data
below are read off from \Cref{thm:complete-spectrum}, with the odd
primes numbered as in \eqref{eq:global-prime-decomp}.

\smallskip\noindent
\textbf{(a) The running example.} Take $\ell=5$ and
$N=M=3\cdot5\cdot7\cdot11\cdot13=15015$, so $\varepsilon=0$, $t=5$ and
$(k_1,\ldots,k_5)=(2,4,6,2,12)$. Only $r_4=11$ has $g_4=5>1$, so
$I=\{1,2,3,5\}$, $J=\{4\}$, $\mathcal S_i=\{k_i,-1\}$ for $i\in I$, and
$\mathcal S_4=\{2\}\cup\mathcal P_{11,1,5}$, where $\mathcal P_{11,1,5}$
consists of the five periods $2\cos(2\pi j/11)$, each of local
multiplicity $2$. Let $\eta$ be one of them. Here $h_M=1152$, whereas
$\varphi(M)=5760$. Since $(5-1)(7-1)=24=(3-1)(13-1)$, the tuples
\[
 \alpha=(-1,4,6,\eta,-1),\qquad \beta=(2,-1,-1,\eta,12),
 \qquad \sigma=\tau=1,
\]
have $U=\{2,3\}$, $V=\{1,5\}$ and $k_U=k_V=24$, and both give $24\eta$.
No third tuple does, since only $\{2,3\}$ and $\{1,5\}$ among the
subsets of $I$ have $k_A=24$. Both have two elements, so $-24\eta$ is
not an eigenvalue.

\smallskip\noindent
\textbf{(b) A deeper level at $r\mid\ell$.} For
$N=M=3\cdot5^2\cdot7\cdot11\cdot13=75075$ one has $b_2=2$, and
$\mathcal S_2$ gains the five periods of $\mathcal P_{5,2,5}$. The
collision of (a) persists, and by \Cref{lem:rational-proportionality}
the new periods take part in no exchange.

\smallskip\noindent
\textbf{(c) The sign at $2$.} For $N=M=2\cdot3\cdot7\cdot11\cdot13=6006$
one has $\varepsilon=1$, primes $(3,7,11,13)$, $I=\{1,2,4\}$ and
$(k_1,k_2,k_4)=(2,6,12)$. Since $(3-1)(7-1)=13-1$, the tuples
$(2,6,\eta,-1)$ with $\sigma=1$ and $(-1,-1,\eta,12)$ with $\tau=-1$
both give $-12\eta$. Here $|U|+|V|=3$ is odd, so the collision needs
the factor $2$: in $\Gamma_{5,3003}$ the same tuples give $-12\eta$ and
$12\eta$.

\smallskip\noindent
\textbf{(d) Equal values of $k_r$ do not suffice.} For $\ell=3$ and
$N=M=3\cdot5\cdot7\cdot13=1365$, the pairs $(g_i,k_i)$ are $(1,2)$,
$(1,4)$, $(3,2)$, $(3,4)$. Although $k_3=k_1$ and $k_4=k_2$, only
$I=\{1,2\}$ admits exchanges, and its subset products $1,2,4,8$ are
distinct. Thus $\Gamma_{3,1365}$ has no spectral collisions.

\smallskip\noindent
\textbf{(e) Deeper levels alone.} For $\ell=17$ and
$M=3\cdot5\cdot7\cdot13\cdot17^2$ all $g_i$ equal $1$, but the level-$2$
periods $\theta$ at $17$ have degree $17$, and the tuples
$(-1,4,6,-1,\theta)$ and $(2,-1,-1,12,\theta)$ both give $24\theta$.
\end{expl}

\subsection{The exact number of distinct eigenvalues}
\label{subsec:distinct-spectrum}

Write $\Spec_{\mathrm{dist}}(X)$ for the set of distinct eigenvalues of
a graph $X$ and $s_{\ell,n}=|\Spec_{\mathrm{dist}}(\Gamma_{\ell,n})|$
for $n\ge2$. With $I$, $J$ and $z_T(A)$ as before
\Cref{thm:spectral-collisions}, put
\[
 s_i=|\mathcal S_i|=1+\sum_{c=1}^{b_i}g_i r_i^{c-1}
     =1+g_i\frac{r_i^{b_i}-1}{r_i-1}.
\]
Indeed, distinct levels have different minimal-polynomial degrees, and
no period equals the degree eigenvalue $k_i$, by
\Cref{thm:Eisenstein,lem:rational-proportionality}.
The two counts needed below are
\begin{equation}\label{eq:two-collision-counts}
 d_0(T)=\#\{z_T(A):A\subseteq T\},\qquad
 d_1(T)=2\#\{k_A:A\subseteq T\}.
\end{equation}
In particular, $d_\varepsilon(\varnothing)=2^\varepsilon$.

\begin{thm}[Number of distinct eigenvalues]\label{thm:distinct-eigenvalues}
At the canonical modulus,
\begin{equation}\label{eq:distinct-eigenvalue-formula}
 s_{\ell,M}=\left(\prod_{j\in J}s_j\right)
 \sum_{T\subseteq I}\left(d_\varepsilon(T)\prod_{i\in I\setminus T}(s_i-2)\right).
\end{equation}
For $N=mM$, one has $s_{\ell,N}=s_{\ell,M}$ if $m=1$ and
$s_{\ell,N}=s_{\ell,M}+1$ if $m>1$.
\end{thm}

\begin{proof}
Choose one proportionality class in each $\mathcal S_i$ and let
$T\subseteq I$ consist of the indices where the class $\{k_i,-1\}$
is chosen. At every remaining index the class fixes the local eigenvalue.
There are $s_j$ choices at each $j\in J$ and $s_i-2$ at each
$i\in I\setminus T$. Within $T$, choose $k_i$ for $i\in A$ and $-1$
for $i\in T\setminus A$. Their product is $z_T(A)$.
If $\varepsilon=0$ this gives $d_0(T)$ scalars.
If $\varepsilon=1$ the sign at $2$ gives the two values $\pm k_A$
for each distinct positive $k_A$, hence $d_1(T)$ scalars.
The fixed factors are nonzero, and \Cref{thm:spectral-collisions}
makes the sets of eigenvalues from different choices of classes disjoint.
Summation gives \eqref{eq:distinct-eigenvalue-formula}.
Finally, \eqref{eq:blowup-spectrum} scales all canonical eigenvalues
by $m$ and adds the distinct value $0$ exactly when $m>1$.
\end{proof}

\begin{cor}[Collision-free tensor spectra]\label{cor:collision-free}
One has $s_{\ell,M}\le2^\varepsilon\prod_{i=1}^t s_i$.
For $\varepsilon=0$, equality holds if and only if no distinct
$A,B\subseteq I$ satisfy both $k_A=k_B$ and
$|A|\equiv |B|\pmod 2$. For $\varepsilon=1$, equality holds if and
only if the products $k_A$, $A\subseteq I$, are pairwise distinct.
\end{cor}

\begin{proof}
The upper bound counts all choices of a sign and of a local value at
each odd prime. For fixed $T$ as in the preceding proof, two distinct
subsets give equal signed products precisely when their positive
products and their cardinality parities agree. With a free sign at $2$,
equality of the positive products suffices. Any such pair in $T$
also gives a pair in $I$, by choosing $-1$ at every index of
$I\setminus T$ in both products. Conversely, every collision for
$T=I$ occurs in the spectrum, by fixing the same values on $J$.
\end{proof}

\begin{rem}[Comparing subset products via prime valuations]
Let $p_1,\ldots,p_d$ be the primes dividing $k_I$. Unique factorization
gives $k_A=k_B$ exactly when
$\sum_{i\in A} v_{p_j}(k_i)=\sum_{i\in B} v_{p_j}(k_i)$ for every
$j$. Thus \eqref{eq:two-collision-counts} can be evaluated in integer
arithmetic, retaining also the parity of $|A|$ when $M$ is odd.
\end{rem}

\begin{expl}[Distinct eigenvalues in \Cref{ex:collisions}]
\label{ex:collisions-count}
In case (a), $s_4=6$ and $s_i=2$ for $i\in I$, so only $T=I$
contributes. The $16$ signed products $z_I(A)=(-1)^{4-|A|}k_A$ take
$15$ values, the only coincidence being
$z_I(\{2,3\})=z_I(\{1,5\})=24$. Hence
$s_{5,15015}=6\cdot15=90<96=\prod_is_i$. In case (c), $J=\{3\}$ with
$s_3=6$. The products $k_A$, $A\subseteq I$, take $7$ values and the
signed products $z_I(A)$ take $8$, so $s_{5,6006}=6\cdot14=84<96$,
whereas $s_{5,3003}=6\cdot8=48=\prod_is_i$. This agrees with
\Cref{cor:collision-free}, since $\{1,2\}$ and $\{4\}$ have
cardinalities of different parity. The same computation gives
$s_{5,75075}=330<336$ in case (b) and $s_{3,1365}=64=\prod_is_i$ in
case (d).
\end{expl}

\section{Eigenvalue multiplicities and their maximum}
\label{sec:multiplicities}

Let $\mult_{\ell,n}(\lambda)$ denote the multiplicity of $\lambda$ in
the adjacency spectrum of $\Gamma_{\ell,n}$. By \Cref{lem:local-image}
and the Chinese remainder theorem, the factorization
\eqref{eq:global-prime-decomp} gives $h_M=\prod_i k_i$, since
the factor at $2$, when present, has degree $1$. At $r_i^{b_i}$ the local eigenvalue $k_i$ has
multiplicity $1$, and each period has multiplicity $k_i$ by
\eqref{eq:local-spectrum}. We sum these local contributions over
the choices identified in \Cref{thm:spectral-collisions}.

\subsection{Exact multiplicities and a subset-product recurrence}
For $T\subseteq I$ and $z\in\Q^\times$, put
\begin{equation}\label{eq:weight-definition}
 W_T(z)=\sum_{\substack{A\subseteq T\\z_T(A)=z}} k_{T\setminus A}.
\end{equation}
Let $R_T^{\mathrm{sgn}}(z)=\#\{A\subseteq T:z_T(A)=z\}$ and, for
$n\in\Z_{\ge1}$, let $R_T(n)=\#\{A\subseteq T:k_A=n\}$.
Each contributing subset has $k_A=|z|$, so
\begin{equation}\label{eq:weight-count}
 W_T(z)=\frac{k_T}{|z|}R_T^{\mathrm{sgn}}(z).
\end{equation}

\begin{thm}[Multiplicity for fixed local classes]\label{thm:weighted-multiplicity}
Choose one class in each $\mathcal S_i$ and let $T\subseteq I$ consist
of the indices where it equals $\{k_i,-1\}$. For $i\notin T$, let
$\alpha_i$ be the unique element of its class, and put
\[
 a=\prod_{i\notin T}\alpha_i,\qquad
 w=\prod_{i\notin T}\mult_{\ell,r_i^{b_i}}(\alpha_i),
\]
where the products range over the odd-prime indices in
$\{1,\ldots,t\}\setminus T$. For each scalar
$z=\sigma z_T(A)$ with $A\subseteq T$ and $\sigma\in\Sigma_\varepsilon$,
the eigenvalue $\lambda=az$ has multiplicity
\[
 \mult_{\ell,M}(\lambda)=
 \begin{cases}
 w W_T(z),&\varepsilon=0,\\
 w\bigl(W_T(z)+W_T(-z)\bigr),&\varepsilon=1 .
 \end{cases}
\]
In particular, for $n=|z|$ one has
\begin{equation}\label{eq:multiplicity-unsigned}
 \mult_{\ell,M}(\lambda)\le\frac{w k_T}{n}R_T(n),
\end{equation}
with equality when $\varepsilon=1$.
\end{thm}

\begin{proof}
Choosing $k_i$ on $A$ and $-1$ on $T\setminus A$ contributes
multiplicity $w k_{T\setminus A}$. For odd $M$ we sum over precisely
the subsets satisfying $z_T(A)=z$. For even $M$ the two eigenvalues
of $K_2$ each have multiplicity $1$. Thus each subset with $k_A=|z|$
contributes once, with the sign at $2$ determined by $z$.
\Cref{thm:spectral-collisions} excludes contributions from any other
choice of classes. Now apply \eqref{eq:weight-count} and
$R_T^{\mathrm{sgn}}(n)+R_T^{\mathrm{sgn}}(-n)=R_T(n)$.
\end{proof}

\begin{prop}[Recurrence for the subset-product weights]\label{prop:weight-recurrence}
One has $W_\varnothing(1)=1$ and $W_\varnothing(z)=0$ for $z\ne1$.
For $T\subseteq I$, $i\in I\setminus T$ and $z\in\Q^\times$,
\begin{equation}\label{eq:weight-recurrence}
 W_{T\cup\{i\}}(z)=k_i W_T(-z)+W_T(z/k_i).
\end{equation}
\end{prop}
\begin{proof}
The choice $-1$ at $i$ requires the previous scalar $-z$ and has
multiplicity $k_i$. The choice $k_i$ requires the previous scalar
$z/k_i$ and has multiplicity $1$. Summing gives the recurrence.
\end{proof}

\begin{expl}[Multiplicities in \Cref{ex:collisions}]
\label{ex:collisions-mult}
In case (a), $24\eta$ arises from $T=I$ with $a=\eta$ and $w=k_4=2$,
and \Cref{thm:weighted-multiplicity} gives
$\mult_{5,15015}(24\eta)=w\,(k_{\{1,5\}}+k_{\{2,3\}})=96$, each
colliding tuple contributing $48$. The eigenvalue $12\eta$ also has
multiplicity $96$, but from the single subset $\{1,3\}$, so a large
multiplicity alone does not detect a collision. In case (c),
$\mult_{5,6006}(-12\eta)=2\,(k_4+k_{\{1,2\}})=48$, whereas in
$\Gamma_{5,3003}$ the eigenvalues $\mp12\eta$ each have multiplicity
$24$. These values, and those of \Cref{ex:collisions,ex:collisions-count},
agree with a direct computation of
$\lambda_a=\sum_{u\in H_{\ell,M}}\zeta_M^{au}$, $a\in\Z/M$.
\end{expl}

\subsection{The maximal multiplicity}
\label{subsec:maximal-multiplicity}
The following bound on $R_T(n)$ will distinguish the products of
periods from all other eigenvalues.

\begin{lem}[A bound for multiplicative partitions]\label{lem:factorization-injection}
For $n\ge2$ there are at most $n-1$ unordered factorizations
$n=a_1\cdots a_h$ with $2\le a_1\le\cdots\le a_h$, including
the one-factor representation. Consequently, for a finite list of
pairwise distinct integers at least $2$, at most $n-1$ subsets have
product $n$. Only the empty subset has product $1$.
\end{lem}

\begin{proof}
To a factorization associate
$x=\sum_{j=1}^h1/(a_1\cdots a_j)$. Since $a_j\ge a_1$, comparison with the infinite geometric series gives
$1/a_1\le x<1/(a_1-1)$. Hence $a_1=\lceil 1/x\rceil$.
If $a_1x-1=0$, the factorization has ended. Otherwise $a_1x-1$
has the same form with first factor $a_2$, so iteration recovers all
the factors. Every prefix product divides $n$, and $0<x<1$. Thus $nx$
is an integer in $\{1,\ldots,n-1\}$ which determines the factorization.
For a list of pairwise distinct factors, each unordered factorization
determines at most one subset of the list.
\end{proof}

\begin{thm}[The maximal spectral multiplicity]\label{thm:maximum-spectral-multiplicity}
At the canonical modulus $M$ one has
\begin{equation}\label{eq:maximum-multiplicity}
 \max_{\lambda\in\Spec_{\mathrm{dist}}(\Gamma_{\ell,M})}
    \mult_{\ell,M}(\lambda)=h_M.
\end{equation}
The eigenvalues of this multiplicity are precisely the products
\begin{equation}\label{eq:maximal-eigenvalue-classification}
 \lambda=\sigma\prod_{i=1}^t\eta_i,
 \qquad \eta_i\in\mathcal P_i,\quad \sigma\in\Sigma_\varepsilon .
\end{equation}
Distinct choices in \eqref{eq:maximal-eigenvalue-classification}
give distinct eigenvalues. Their number is
\begin{equation}\label{eq:number-of-maximal-eigenvalues}
 A_{\ell,M}=2^\varepsilon\prod_{i=1}^t(s_i-1)
 =2^\varepsilon\prod_{i=1}^t
       \left(g_i\frac{r_i^{b_i}-1}{r_i-1}\right).
\end{equation}
\end{thm}

\begin{proof}
Use $T,w,z$ from \Cref{thm:weighted-multiplicity} and put $n=|z|$.
Since $g_i$ is odd, each $k_i=(r_i-1)/g_i$ is even and at least $2$.
Every local multiplicity outside $T$ is at most $k_i$, so
$w k_T\le\prod_i k_i=h_M$. By \eqref{eq:multiplicity-unsigned},
\[
 \mult_{\ell,M}(\lambda)\le \frac{w k_T}{n}R_T(n)
                          \le \frac{h_M}{n}R_T(n).
\]
For $i\in T\subseteq I$ we have $k_i=r_i-1$. The $r_i$ are distinct,
so these $k_i$ are pairwise distinct. For $n\ge2$,
\Cref{lem:factorization-injection} gives $R_T(n)\le n-1$, and hence
$\mult_{\ell,M}(\lambda)<h_M$.

For $n=1$ the only contributing subset is $A=\varnothing$.
All the chosen eigenvalues on $T$ are then $-1$, and the sign at $2$,
when present, is fixed by $z$. Thus the multiplicity equals $w k_T$.
It equals $h_M$ precisely when every choice outside $T$ has
multiplicity $k_i$, which means it is a period. Since $-1$ is itself
the level-one period at each $i\in T$, the maximizing eigenvalues
are exactly those in \eqref{eq:maximal-eigenvalue-classification}.
Two such products cannot differ by an exchange $k_i\leftrightarrow-1$,
because neither uses a local degree eigenvalue. By
\Cref{thm:spectral-collisions}, equality forces every period and the
sign to agree. Counting the $s_i-1$ periods at each odd prime proves
\eqref{eq:number-of-maximal-eigenvalues}. For $M=2$, the empty product
gives the two eigenvalues $1$ and $-1$, each of multiplicity $h_2=1$.
\end{proof}

\begin{cor}[Maximal multiplicity at noncanonical moduli]\label{cor:maximum-blowup}
For $M=N_\ell^*$ and $N=mM$,
\[
 \max_{\lambda\in\Spec_{\mathrm{dist}}(\Gamma_{\ell,N})}
   \mult_{\ell,N}(\lambda)=
 \begin{cases}
 h_M,&m=1,\\
 N-M,&m>1.
 \end{cases}
\]
For $m>1$, only the eigenvalue $0$ attains the maximum.
\end{cor}

\begin{proof}
By \eqref{eq:blowup-spectrum}, scaling each canonical eigenvalue
by $m$ preserves its multiplicity. If $m>1$, the additional eigenvalue
$0$ has multiplicity $(m-1)M\ge M>h_M$, since $h_M\le\varphi(M)<M$.
Now apply \Cref{thm:maximum-spectral-multiplicity}.
\end{proof}

\section{Norms of canonical periods and eigenvalues}
\label{sec:norms}

By \Cref{thm:complete-spectrum}, every eigenvalue of $\Gamma_{\ell,M}$ is
a product of local eigenvalues: local degrees $k_r$, a sign at $2$, and
canonical periods. In particular, by the proof of
\Cref{thm:canonical-nonvanishing}, the values $F_{\ell,M}(\zeta_d)$ with
$d\mid M$ are such products, and every eigenvalue is a Galois conjugate
of one of them (\Cref{subsec:eigenvalue-norms}). The arithmetic of the eigenvalues therefore
reduces to that of the periods. In this section we study their norms.

\subsection{Period fields and norms}
Let $r$ be an odd prime, $t=v_r(\ell)$ and $1\le c\le t+1$, and keep
the notation of \Cref{sec:periods}: $n=r^c$, $G_c=(\Z/n)^\times$,
$H_c=H_{\ell,n}$, $g=g_r$, $k=k_r$ and $\nu=\nu_c=r^{c-1}g$. Let
$K=K_{r,c}$ be the fixed field of $H_c$ in $\Q(\zeta_n)$, so that
$K/\Q$ is cyclic of degree $\nu$ with Galois group $G_c/H_c$. By
\Cref{thm:Eisenstein}, $K=\Q(\eta)$ for $\eta=\eta_{r,c,0}$, and the
conjugates of $\eta$ are the periods $\eta_j=\eta_{r,c,j}$,
$0\le j<\nu$. Hence
$\Nm(\eta):=N_{K/\Q}(\eta)=\prod_{j=0}^{\nu-1}\eta_j\in\Z$, and $\Nm(\eta)\neq0$ by \Cref{lem:local-nonvanishing}. Since $\nu$ is odd,
$\Nm(\eta)=-\Psi_{r,c,\ell}(0)$ is the negative of the constant term of
the period polynomial. For $\ell=p$ prime and $c=2$, the number $\eta$ is the
Heilbronn sum, and $\Nm(\eta)$ is its norm, studied by Fouch\'e
\cite{Fouche1984} and tabulated, with factorizations, by Yamamura
\cite{Yamamura1995}.

\subsection{Congruences for the norm}

\begin{thm}[Norm congruence]\label{thm:norm-congruence}
With the notation above, the following hold.
\begin{enumerate}
\item[(a)] $\Nm(\eta)\equiv k^{g}\equiv -g^{-g}\pmod r$. In particular
$r\nmid \Nm(\eta)$.
\item[(b)] The class of $\Nm(\eta)$ modulo $r^c$ lies in $H_c$.
Consequently $\Nm(\eta)\bmod r^c$ is the unique element of $H_c$ that
is congruent to $-g^{-g}$ modulo $r$, and $\Nm(\eta)^k\equiv1\pmod{r^c}$.
\end{enumerate}
\end{thm}

\begin{proof}
(a) Let $\mathfrak p=(\zeta_n-1)$ be the prime of $\Q(\zeta_n)$ above $r$.
Since $\zeta_n\equiv1\pmod{\mathfrak p}$, each $\eta_j$ is congruent to
$|H_c|=k$ modulo $\mathfrak p$. Hence $\Nm(\eta)\equiv k^\nu\pmod{\mathfrak p}$.
Both sides are rational integers and $\mathfrak p\cap\Z=r\Z$, so the
congruence holds modulo $r$. By Fermat's little theorem
$k^\nu=k^{gr^{c-1}}\equiv k^g\pmod r$. Finally $gk=r-1\equiv-1$, so
$k\equiv-g^{-1}\pmod r$; as $g$ is odd, $k^g\equiv-g^{-g}$. Since
$k\mid r-1$, $k$ is prime to $r$.

(b) By (a), the ideal $\eta\mathcal O_K$ is prime to $r$. Let
$\mathfrak q$ be a prime of $K$ above a prime $l\neq r$. The Frobenius
of $l$ in $\Gal(\Q(\zeta_n)/\Q)\simeq G_c$ is the class of $l$, so the
residue degree $f$ of $\mathfrak q$ is the order of $l$ in $G_c/H_c$,
and $N\mathfrak q=l^f$ lies in $H_c$ modulo $n$. Hence
$|\Nm(\eta)|=N(\eta\mathcal O_K)=\prod_{\mathfrak q}N\mathfrak q^{\,v_{\mathfrak q}(\eta)}$
lies in $H_c$ modulo $n$, and so does $\Nm(\eta)$, because $-1\in H_c$.
Reduction modulo $r$ is injective on $H_c$ by \Cref{lem:local-image},
which together with (a) determines $\Nm(\eta)\bmod n$. Finally $H_c$ has
order $k$.
\end{proof}

At the prime level $c=1$, part~(b) says nothing beyond (a). At the
levels $c\ge2$, which occur only when $r\mid\ell$, it determines the norm
modulo $r^c$.

\begin{expl}
For $\ell=3$ and $r=73$ one has $g=3$, $k=24$ and $\Nm(\eta)=27$, while
$-3^{-3}\equiv27\pmod{73}$. For $\ell=3$ and $r=79$, $\Nm(\eta)=-41\equiv
38\equiv 26^3\pmod{79}$. For the Heilbronn sums at $p^2$ one has $g=1$,
and the unique element of $H_2$ congruent to $-1$ modulo $p$ is $-1$;
indeed $\Nm(\eta)=97\equiv-1\pmod{49}$ for $p=7$,
$\Nm(\eta)=-243\equiv-1\pmod{121}$ for $p=11$, and
$\Nm(\eta)=12167\equiv-1\pmod{169}$ for $p=13$.
\end{expl}

\begin{rem}[Heilbronn sums]\label{rem:Fouche-congruence}
For $\ell=r=p$ and $c=2$, part~(a) is \cite[Lemma~3.1(a)]{Fouche1984},
proved there by the same argument, and part~(b) is the congruence
$\Nm(\eta)\equiv-1\pmod{p^2}$ of \cite[(1.2)]{Fouche1984}. Fouch\'e
deduces it from the complete splitting of the prime divisors of the norm, which uses that
the period field has prime degree (\Cref{cor:Fouche}). The proof of
part~(b) needs only the residue degrees, so it applies at every level
$c\ge2$ and for every $g$.
\end{rem}

\begin{rem}[No Teichm\"uller lifting rule at prime level]\label{rem:no-r2}
At $c=1$ the subgroup $H_1$, and hence $\Nm(\eta)$, is determined by $r$
and $g$, but \Cref{thm:norm-congruence}(b) gives no information beyond
(a). In particular, $\Nm(\eta)$ need not be congruent modulo $r^2$ to
the Teichm\"uller lift of $-g^{-g}$. For $\ell=3$ and $r=73$ one has
$\Nm(\eta)=27$, and $27^{24}\not\equiv1\pmod{73^2}$, whereas the
Teichm\"uller lift of $27$ has order dividing $24$ modulo $73^2$.
\end{rem}

\subsection{Prime divisors of the norm}

\begin{thm}[Prime divisors of $\Nm(\eta)$]\label{thm:norm-divisors}
Let $l\neq r$ be a prime, and let $f$ be the order of the class of $l$
in the cyclic group $G_c/H_c$, which is the residue degree of $l$ in
$K$.
\begin{enumerate}
\item[(i)] $\eta\notin l\,\mathcal O_K$.
\item[(ii)] If $l\mid \Nm(\eta)$, then $l$ is not inert in $K$; that is,
$f<\nu$.
\item[(iii)] $f$ divides $v_l(\Nm(\eta))$.
\end{enumerate}
\end{thm}

\begin{proof}
(i) We show $\eta\notin l\,\Z[\zeta_n]$. If $c=1$, then
$\zeta_r,\ldots,\zeta_r^{r-1}$ is a $\Z$-basis of $\Z[\zeta_r]$, and
$\eta$ is a sum of distinct basis elements. If $c\ge2$, then
$\Z[\zeta_n]$ is free over $\Z[\zeta_{n/r}]$ with basis
$1,\zeta_n,\ldots,\zeta_n^{r-1}$, because $\zeta_n$ is a root of the
monic polynomial $x^r-\zeta_{n/r}$ of degree $[\Q(\zeta_n):\Q(\zeta_{n/r})]=r$.
Writing $u=j_u+rq_u$ with $0\le j_u<r$, we get
$\eta=\sum_{u\in H_c}\zeta_{n/r}^{\,q_u}\zeta_n^{\,j_u}$, and the $j_u$ are pairwise distinct by \Cref{lem:local-image}. In both
cases some coordinate of $\eta$ is a root of unity, which is not
divisible by $l$. Since $\mathcal O_K=\Z[\zeta_n]\cap K$, an element
$x\in K$ with $x/l\in\Z[\zeta_n]$ satisfies $x/l\in\mathcal O_K$.
Hence $l\,\Z[\zeta_n]\cap K=l\,\mathcal O_K$, and $\eta\notin l\,\mathcal O_K$.

(ii) The prime $l$ is unramified in $K$, and $l\,\mathcal O_K$ is the
product of the distinct primes above $l$. If $l$ is inert, then
$l\,\mathcal O_K$ is prime, and by (i) it does not contain $\eta$.
Hence no prime above $l$ divides $\eta$, so $l\nmid \Nm(\eta)$.

(iii) If $\mathfrak q_1,\ldots,\mathfrak q_s$ are the primes above $l$,
each of norm $l^f$, then
$v_l(\Nm(\eta))=f\sum_iv_{\mathfrak q_i}(\eta)$.
\end{proof}

\begin{cor}[Prime degree]\label{cor:norm-prime-degree}
Suppose $\nu=r^{c-1}g$ is prime, that is, either $c=1$ and $g$ is prime,
or $c=2$ and $g=1$. Then every prime divisor $l\neq r$ of $\Nm(\eta)$
splits completely in $K$, that is, $l\bmod r^c\in H_{\ell,r^c}$.
\end{cor}

\begin{proof}
In a cyclic extension of prime degree, an unramified prime either
splits completely or is inert.
\end{proof}

\begin{cor}[Fouch\'e]\label{cor:Fouche}
\textup{(\cite[Theorem~1(a)]{Fouche1984})} Let $p$ be an odd prime and let
$\eta_p=\sum_{u\in H_{p,p^2}}\zeta_{p^2}^{u}$ be the Heilbronn sum. If a
prime $l$ divides $\Nm(\eta_p)$, then $l^{p-1}\equiv1\pmod{p^2}$.
\end{cor}

\begin{proof}
Take $\ell=p$, $r=p$ and $c=2$ in \Cref{cor:norm-prime-degree}; then
$g=1$, $\nu=p$, and $l=p$ is excluded by \Cref{thm:norm-congruence}.
Finally $H_{p,p^2}$ is the set of $p$-th powers of units modulo $p^2$, that is,
the units $u$ with $u^{p-1}\equiv1\pmod{p^2}$.
\end{proof}

\begin{rem}[Relation to Fouch\'e's theorem]\label{rem:Fouche-scope}
Fouch\'e treats only Heilbronn sums, where $\nu=p$ is prime; his proof
of \cite[Theorem~1(a)]{Fouche1984} contains part~(ii) of
\Cref{thm:norm-divisors} in that case, deduced from
\cite[Lemma~3.1(b)]{Fouche1984}. \Cref{thm:norm-divisors} extends the
argument to all canonical periods. All three parts of
\Cref{thm:norm-divisors} hold also when the period field has composite
degree; only the stronger conclusion of complete splitting in
\Cref{cor:norm-prime-degree} can fail there (\Cref{rem:kummer}).
Fouch\'e also proves the converse of \Cref{cor:Fouche} for $l=2$, and for
$l=3$ when $p\equiv1\pmod3$.
\end{rem}

\begin{rem}[Prime and composite degree]\label{rem:kummer}
At prime level $c=1$, a prime $l\neq r$ is a $g$-th power residue
modulo $r$ if and only if the period polynomial splits into (not
necessarily distinct) linear factors modulo $l$ \cite{Evans1989}; if
$l$ does not divide the index $[\mathcal O_K:\Z[\eta]]$, the
Dedekind--Kummer theorem, together with the transitivity of the Galois
action on the primes above $l$, shows that one root modulo $l$
suffices. For $g$ prime, \Cref{cor:norm-prime-degree} gives
this conclusion for the prime divisors of the norm without any
condition on the index. In composite degree the
conclusion of \Cref{thm:norm-divisors}(ii) cannot be strengthened to
complete splitting. For $\ell=9$ and $r=109$ one has $g=\nu=9$ and
$\Nm(\eta)=2008=2^3\cdot251$. Here $251$ splits completely, while $2$ has residue degree $f=3$ in
$K$ and occurs with exponent $3$, in accordance with
\Cref{thm:norm-divisors}(iii). In particular $2$ divides the index
$[\mathcal O_K:\Z[\eta]]$: since $2\mid\Nm(\eta)=-\Psi_{r,1,\ell}(0)$,
the period polynomial has the root $0$ modulo $2$, whereas if $2$ did
not divide the index, the Dedekind--Kummer theorem would factor it
modulo $2$ into three irreducible cubics, one for each of the three
primes of residue degree $3$ above $2$.
\end{rem}

\begin{rem}[Numerical evidence and units]
Let $L=\{3,5,7,9,15,21,25,27,35,39,45,63\}$. For the $164$ triples
$(\ell,r,c)$ with $\ell\in L$, $r<110$, $r^c\le200$ and
$(c,g)\ne(1,1)$, an exact computation of $\Nm(\eta)$ confirms
\Cref{thm:norm-congruence,thm:norm-divisors}. The only triples with a
prime divisor of the norm that does not split completely are
$(9,109,1)$, $(45,109,1)$ and $(63,109,1)$; all three have $g=9$, hence
the same period, and give the example of \Cref{rem:kummer}. Many
periods are units, for instance for $(\ell,r)=(7,29)$ and $(5,71)$,
where $k=4$ and $14$ and $\Nm(\eta)=-1$, so $\eta$ is not of the form
$2\cos(2\pi a/r)$. For $k=4$ and $c=1$ this always happens: writing
$H_1=\{\pm1,\pm u\}$ and $\zeta=\zeta_r$, one has
\[
    \eta=\zeta^{-1}(1+\zeta^{1+u})(1+\zeta^{1-u}),
\]
and $1+\zeta^a=(1-\zeta^{2a})/(1-\zeta^a)$ is a unit for
$a\not\equiv0\pmod r$. For a fixed odd prime subgroup size, Habegger
showed that the Gaussian period attached to the subgroup of
$\F_r^\times$ of that order is a unit for only finitely many primes $r$
\cite[Corollary~2]{Habegger2018}. Here $k$ is even, and for $k=4$ every
period of level $1$ is a unit, as shown above. When a canonical period
is a unit remains open in general.
\end{rem}

\subsection{Norms of eigenvalues}
\label{subsec:eigenvalue-norms}
Every eigenvalue $F_{\ell,M}(\zeta_M^a)$ of $\Gamma_{\ell,M}$ is a Galois
conjugate of $F_{\ell,M}(\zeta_d)$, where $d=M/\gcd(a,M)$; in
particular both have the same norm. Write $d=\prod_r r^{c_r}$ with
$0\le c_r\le b_r$. By the proof of \Cref{thm:canonical-nonvanishing},
\[
    F_{\ell,M}(\zeta_d)=\pm\prod_{\substack{r\mid M\ \mathrm{odd}\\c_r=0}}k_r
      \prod_{\substack{r\mid M\ \mathrm{odd}\\c_r>0}}\alpha_r,
\]
where each $\alpha_r$ is a Galois conjugate of the canonical period
$\eta_{r,c_r,0}$, and the sign comes from the factor at $2$.

\begin{cor}[Prime divisors of norms of eigenvalues]\label{cor:norm-values}
Let $\lambda=F_{\ell,M}(\zeta_d)$ with $d\mid M$, and let $l$ be a prime with $l\nmid\prod_{r\ \mathrm{odd},\,c_r=0}k_r$ and
$l\nmid d$. If $l$ divides $N_{\Q(\zeta_d)/\Q}(\lambda)$,
then for some odd prime $r$ with $c_r>0$, the prime $l$ divides
$\Nm(\eta_{r,c_r,0})$; in particular $l$ is not inert in $K_{r,c_r}$.
\end{cor}

\begin{proof}
The norm is multiplicative, and the norm of $\alpha_r$ from
$\Q(\zeta_d)$ is a power of $N_{K_{r,c_r}/\Q}(\eta_{r,c_r,0})$. Apply
\Cref{thm:norm-divisors}.
\end{proof}

\section{Spanning trees}
\label{sec:trees}

Let $\tau(X)$ denote the number of spanning trees of a connected graph
$X$. By Kirchhoff's matrix-tree theorem, if $X$ is connected and
$d$-regular on $n$ vertices, then
\begin{equation}\label{eq:kirchhoff}
    \tau(X)=\frac1n\prod_{\lambda}(d-\lambda),
\end{equation}
where $\lambda$ runs over the adjacency eigenvalues of $X$, with
multiplicity, after removing one copy of $d$. Since $\Gamma_{\ell,N}$ is
connected, $h_N$ is a simple eigenvalue. By
\Cref{thm:complete-spectrum}, the eigenvalues of $\Gamma_{\ell,M}$ are
the values $F_{\ell,M}(\zeta_M^a)$, $a\in\Z/M$, so
\begin{equation}\label{eq:tree-resultant}
    M\,\tau(\Gamma_{\ell,M})
    =\prod_{a=1}^{M-1}\bigl(h_M-F_{\ell,M}(\zeta_M^a)\bigr)
    =\Bigl|\operatorname{Res}\Bigl(h_M-F_{\ell,M}(x),\,
      \frac{x^M-1}{x-1}\Bigr)\Bigr|.
\end{equation}
Thus $\tau(\Gamma_{\ell,M})$ is an arithmetic invariant of the
power-residue Fekete polynomial $F_{\ell,M}$. For $\ell=1$ the spectrum
is integral, and the number of spanning trees of unitary Cayley graphs
was determined by Ba\v{s}i\'c and Ili\'c \cite{BasicIlic2015}. For
circulant graphs with fixed jumps, Mednykh and Mednykh showed that the
number of spanning trees on $n$ vertices has the form $n\,a(n)^2$ for
odd $n$ and $q\,n\,a(n)^2$ for even $n$, where $a(n)$ is an integer and
$q$ is the square-free part of the number of odd jumps among the jumps
in $\{1,\ldots,\lfloor n/2\rfloor\}$
\cite{MednykhMednykh2019}; they extended this, with a case distinction,
to circulant graphs with non-fixed jumps \cite{MednykhMednykh2023}.

The resultant formula \eqref{eq:tree-resultant} and the
reduction in \Cref{thm:tree-blowup} below rely on the same standard
technique. The critical
(sandpile) group, whose order is the number of spanning trees, has been
determined for Paley graphs by Chandler, Sin and Xiang
\cite{ChandlerSinXiang2015} and for the van Lint--Schrijver cyclotomic
strongly regular graphs by Pantangi \cite{Pantangi2019}. For $\ell>1$
the nonzero eigenvalues of $\Gamma_{\ell,N}$ are, up to the factor $m$,
the sign at $2$ and the local degrees $k_r$, products of Gaussian
periods (\Cref{thm:complete-spectrum}), and the results of
\Cref{sec:periods,sec:norms} give much finer arithmetic information.

\subsection{Reduction to the canonical modulus}

\begin{thm}[Blow-up]\label{thm:tree-blowup}
With $N=mM$,
\[
    \tau(\Gamma_{\ell,N})=h_N^{\,N-M}\,m^{M-2}\,\tau(\Gamma_{\ell,M}).
\]
\end{thm}

\begin{proof}
By \eqref{eq:blowup-spectrum}, the nontrivial eigenvalues of
$\Gamma_{\ell,N}$ are $m\lambda$, for the nontrivial eigenvalues
$\lambda$ of $\Gamma_{\ell,M}$, together with $0$ with multiplicity
$N-M$. Since $h_N=mh_M$, \eqref{eq:kirchhoff} gives
\[
    \tau(\Gamma_{\ell,N})
    =\frac1N\,h_N^{\,N-M}\prod_{\lambda}(mh_M-m\lambda)
    =\frac{m^{M-1}}N\,h_N^{\,N-M}\,M\,\tau(\Gamma_{\ell,M}),
\]
and $M/N=1/m$.
\end{proof}

\subsection{Shifted periods}

Keep the notation of \Cref{sec:norms}: $r$ is an odd prime,
$1\le c\le v_r(\ell)+1$, $n=r^c$, $k=k_r$, $K=K_{r,c}$, $\nu=\nu_c$ and
$\eta=\eta_{r,c,0}$. The spanning trees involve the shifted periods
$k-\eta$ instead of $\eta$.

\begin{lem}[Norms of shifted periods]\label{lem:shifted-norm}
\begin{enumerate}
\item[(i)] $\Nm(k-\eta)=\Psi_{r,c,\ell}(k)$, and $r$ divides it exactly
once.
\item[(ii)] For every prime $l\neq r$, $k-\eta\notin l\,\mathcal O_K$.
Consequently, if $l\mid\Nm(k-\eta)$, then $l$ is not inert in $K$, and
the residue degree of $l$ in $K$ divides $v_l(\Nm(k-\eta))$. If
moreover $\nu$ is prime, then $l$ splits completely in $K$, that is,
$l\bmod r^c\in H_{\ell,r^c}$.
\end{enumerate}
\end{lem}

\begin{proof}
(i) The first identity is the definition \eqref{eq:period-polynomial}
of the period polynomial. Its value at $k$ is the constant term of
$\Psi_{r,c,\ell}(x+k)$, which is Eisenstein at $r$ by
\Cref{thm:Eisenstein}.

(ii) As in the proof of \Cref{thm:norm-divisors}(i), it suffices to
show $k-\eta\notin l\,\Z[\zeta_n]$. If $c=1$, write
$-k=k\sum_{a=1}^{r-1}\zeta_r^a$; then
\[
    \eta-k=\sum_{a=1}^{r-1}\bigl(k+\mathbf 1_{a\in H_1}\bigr)\zeta_r^a,
\]
whose coordinates in the $\Z$-basis $\zeta_r,\ldots,\zeta_r^{r-1}$ take
the value $k+1$ and, when $g>1$, also the value $k$. They are not all
divisible by $l$: if $g=1$ they all equal $k+1=r$, and if $g>1$ two of
them are consecutive integers. If $c\ge2$, use the basis
$1,\zeta_n,\ldots,\zeta_n^{r-1}$ of $\Z[\zeta_n]$ over
$\Z[\zeta_{n/r}]$. The constant $-k$ contributes only to the coordinate
at $1$, whereas, by the proof of \Cref{thm:norm-divisors}(i), the
coordinate of $\eta$ at $\zeta_n^{j_u}$ is a root of unity for each
$u\in H_c$ with $j_u\ge1$; such $u$ exist because $|H_c|=k\ge2$ and the
$j_u$ are distinct. The remaining assertions follow exactly as
\Cref{thm:norm-divisors}(ii),(iii) and \Cref{cor:norm-prime-degree}.
\end{proof}

\subsection{Prime-power moduli}

\begin{thm}[Prime-power moduli]\label{thm:tree-prime-power}
Let $r$ be an odd prime, $1\le c\le v_r(\ell)+1$ and $k=k_r$. For
$1\le j\le c$ put
\[
    Q_j=\frac{|N_{K_{r,j}/\Q}(k-\eta_{r,j,0})|}{r},
    \qquad Q=\prod_{j=1}^cQ_j .
\]
Then each $Q_j$ is a positive integer prime to $r$, and
\[
    \tau(\Gamma_{\ell,r^c})
    =r^{-c}\prod_{j=1}^{c}N_{K_{r,j}/\Q}(k-\eta_{r,j,0})^{k}
    =r^{\,c(k-1)}\,Q^{k}.
\]
For each $j$, every prime divisor $l$ of $Q_j$ is not inert in
$K_{r,j}$, and it splits completely in $K_{r,j}$ whenever $\nu_{r,j}$
is prime.
\end{thm}

\begin{proof}
By \eqref{eq:local-spectrum}, the eigenvalues of $\Gamma_{\ell,r^c}$
are $k$, once, and every period $\eta_{r,j,i}$ of level $1\le j\le c$,
with multiplicity $k$. By \eqref{eq:kirchhoff},
$\tau=r^{-c}\prod_j\prod_i(k-\eta_{r,j,i})^k$, and the inner product is
the norm. Since $k$ is even and $\tau>0$, the signs disappear. By
\Cref{lem:shifted-norm}(i), the norm at level $j$ equals $\pm rQ_j$ with
$Q_j$ prime to $r$, and the statements on $l$ follow from
\Cref{lem:shifted-norm}(ii) applied at level $j$.
\end{proof}

Thus, after removing its exact $r$-part $r^{c(k-1)}$, the number of
spanning trees of a canonical prime-power graph is a perfect $k$-th
power. For $g=1$ and $c=1$ the graph is $K_r$ and
$\tau=r^{r-2}$, which is Cayley's formula.

\begin{cor}[Heilbronn level]\label{cor:tree-heilbronn}
Let $p$ be an odd prime, let $\eta_p$ be the Heilbronn sum of
\Cref{cor:Fouche}, and put $Q_p=|\Nm(p-1-\eta_p)|/p$. Then
\[
    \tau(\Gamma_{p,p^2})=p^{\,2p-4}\,Q_p^{\,p-1},
\]
and every prime divisor $l$ of $Q_p$ satisfies
$l^{p-1}\equiv1\pmod{p^2}$.
\end{cor}

\begin{proof}
Here $g=1$, $k=p-1$ and $c=2$. At level $1$ the period is $-1$, and
$\Nm(k-(-1))=p$, so it contributes nothing to $Q$. At level $2$ the
degree $\nu_2=p$ is prime, so every prime divisor of $Q_p$ splits
completely, that is, lies in $H_{p,p^2}$, the group of units $u$ with
$u^{p-1}\equiv1\pmod{p^2}$.
\end{proof}

\Cref{cor:tree-heilbronn} is an analogue, not an extension, of
Fouch\'e's theorem (\Cref{cor:Fouche}): it concerns the shifted
Heilbronn sum $p-1-\eta_p$ instead of $\eta_p$. Since the period field
has prime degree $p$, the conclusion follows directly from
\Cref{lem:shifted-norm}(ii), exactly as \Cref{cor:Fouche} follows from
\Cref{thm:norm-divisors}.

\begin{table}[htbp]
\centering
\small
\begin{tabular}{c l l}
\toprule
$p$ & $Q_p$ & factorization of $Q_p$\\
\midrule
3 & 1 & --- \quad($\Gamma_{3,9}=C_9$, $\tau=9$)\\
5 & 101 & 101\\
7 & 16073 & 16073\\
11 & 5062020723 & $3^{6}\cdot 6943787$\\
13 & 4299489329617 & $23^{2}\cdot239\cdot3469\cdot9803$\\
\bottomrule
\end{tabular}
\caption{The integers $Q_p$ of \Cref{cor:tree-heilbronn}. All listed
prime factors $l$ satisfy $l^{p-1}\equiv1\pmod{p^2}$; for instance
$3^{10}\equiv1\pmod{121}$.}
\label{tab:Up}
\end{table}

\subsection{General canonical moduli}

\begin{thm}[A power structure]\label{thm:tree-power}
Write $M=2^\varepsilon\prod_{i=1}^tr_i^{b_i}$ as in
\eqref{eq:global-prime-decomp} with $t\ge1$, and put
$\kappa=\gcd(k_1,\ldots,k_t)$, an even integer. Then
\[
    M\,\tau(\Gamma_{\ell,M})=(2h_M)^{\varepsilon}A^{\kappa}
\]
for a positive integer $A$. Moreover, for every $i$,
\[
    v_{r_i}\bigl(\tau(\Gamma_{\ell,M})\bigr)\ge b_i(k_i-1),
\]
with equality when $M=r_i^{b_i}$.
\end{thm}

\begin{proof}
By \Cref{thm:complete-spectrum}, the eigenvalues of $\Gamma_{\ell,M}$,
with multiplicity, are the products $\sigma\prod_i\lambda_i$ over
$\sigma\in\Sigma_\varepsilon$ and over local eigenvalues $\lambda_i$
taken with their local multiplicities. For $S\subseteq\{1,\ldots,t\}$,
call a tuple of type $(\sigma,S)$ if $\lambda_i$ is a period exactly for
$i\in S$. Such a tuple has multiplicity $k_S=\prod_{i\in S}k_i$, and its
eigenvalue is $\sigma k_{S^c}\prod_{i\in S}\eta_i$. Put
\[
    P_{\sigma,S}=\prod\Bigl(h_M-\sigma\,k_{S^c}\prod_{i\in S}\eta_i\Bigr),
\]
the product running over all choices of periods $\eta_i$, of all levels,
for $i\in S$. The Galois group of $\Q(\zeta_M)/\Q$ is the product of the
local Galois groups and permutes the periods of each level at each
prime, so $P_{\sigma,S}$ is a rational integer. It is nonzero because
$h_M$ is a simple eigenvalue. By \eqref{eq:kirchhoff},
\[
    M\,\tau(\Gamma_{\ell,M})
    =\prod_{(\sigma,S)\ne(1,\varnothing)}|P_{\sigma,S}|^{k_S}.
\]
The type $(-1,\varnothing)$ occurs only when $\varepsilon=1$, with
$P=2h_M$ and $k_\varnothing=1$. For $S\neq\varnothing$, $\kappa$
divides $k_S$, which proves the first claim. Each $k_i$ is even because
$g_i$ is odd, so $\kappa$ is even.

For the valuation, take $\sigma=1$ and $S=\{i\}$. Then
$h_M-k_{S^c}\eta_i=k_{S^c}(k_i-\eta_i)$, and the product over the
periods of level $j$ at $r_i$ is $k_{S^c}^{\nu_{r_i,j}}\Nm(k_i-\eta_{r_i,j,0})$,
which is divisible by $r_i$ by \Cref{lem:shifted-norm}(i). Hence
$v_{r_i}(|P_{1,\{i\}}|^{k_i})\ge b_ik_i$. All other factors are
integers, and dividing by $M$ removes $r_i^{b_i}$. Equality for
$M=r_i^{b_i}$ is \Cref{thm:tree-prime-power}.
\end{proof}

\begin{rem}[On the power structure]
The argument behind \Cref{thm:tree-power} is elementary. The
eigenvalues other than $h_M$ are grouped by the type $(\sigma,S)$ of the
tuples that produce them; each type is stable under the Galois group,
and each tuple of type $(\sigma,S)$ contributes $k_S$ to the
multiplicity of its eigenvalue, so grouping each type in
\eqref{eq:kirchhoff} gives an integer raised to the power $k_S$. Apart
from the type $(-1,\varnothing)$, all these contributions are divisible
by $\kappa$. A single eigenvalue may receive contributions from several
tuples, even of different types (for instance $24\eta$ in
\Cref{ex:collisions-mult}, of multiplicity $96=48+48$), so the
statement concerns contributions, not multiplicities. A similar
argument applies to any Cayley graph on $\Z/n$ whose connection set is
invariant under multiplication by a subgroup $W$ of $\U_n$, with the
exponent governed by the sizes of the $W$-orbits on the characters,
which depend on their stabilizers; we do not claim novelty for this
mechanism. What is specific to
$\Gamma_{\ell,M}$ is the explicit description of the orbits and the
exact $r$-adic valuation coming from the Eisenstein property
(\Cref{thm:Eisenstein,thm:tree-prime-power}).
\end{rem}

\begin{rem}[Comparison with circulant graphs]
Since $\kappa$ is even, \Cref{thm:tree-power} shows that
$M\tau(\Gamma_{\ell,M})$ is a square for odd $M$, and $2h_M$ times a
square for even $M$, in line with the forms $n\,a(n)^2$ and
$q\,n\,a(n)^2$ of \cite{MednykhMednykh2019,MednykhMednykh2023} recalled
at the beginning of this section. Indeed, for even $M>2$ every jump of
$\Gamma_{\ell,M}$ is odd, and $h_M/2$ of them lie in $\{1,\ldots,M/2\}$;
the square class of $h_M/2$ is that of $2h_M$. The exponent $\kappa$ can be much larger
than $2$: for $M=r$ prime it equals $k_r=(r-1)/g_r$. The valuation
bound need not be sharp: $v_7\bigl(\tau(\Gamma_{1,105})\bigr)=109$,
whereas the bound is $5$.
\end{rem}

\section{Further questions}
\label{sec:further}

\textit{Arithmetic of period fields.}
Which canonical periods are units? For Heilbronn sums, Fouch\'e's table
suggests that this happens only for $p=3,5$ \cite[Section~1]{Fouche1984}.
When does a prime $l$ with $1<f<\nu$ divide $\Nm(\eta)$, as in
\Cref{rem:kummer}? At the prime level, Fourier inversion of the coset
indicators expresses each period, and hence $\Nm(\eta)$, as a
polynomial in the Gauss sums $G(\chi^a)$ attached to a character $\chi$
of order $g$; the question is whether the class of $\Nm(\eta)$ modulo
$r^2$ can be described by a small number of invariants
(\Cref{rem:no-r2}). Discriminants,
integral power bases, and products of periods from different primes
also remain natural questions.

\textit{Critical groups.}
The number $\tau(\Gamma_{\ell,N})$ is the order of the critical
(sandpile) group $K(\Gamma_{\ell,N})$, the torsion part of the cokernel
of the Laplacian. Chandler, Sin and Xiang determined the Smith and
critical groups of Paley graphs \cite{ChandlerSinXiang2015}, and Pantangi
the critical groups of the van Lint--Schrijver cyclotomic strongly
regular graphs \cite{Pantangi2019}. What is $K(\Gamma_{\ell,N})$? For
prime-power moduli, Smith normal form computations give, for instance,
\begin{gather*}
    K(\Gamma_{3,13})\cong(\Z/13)^3\oplus(\Z/5)^4,\qquad
    K(\Gamma_{3,19})\cong(\Z/19)^5\oplus(\Z/11)^6,\\
    K(\Gamma_{5,25})\cong(\Z/25)^3\oplus(\Z/101)^4,
\end{gather*}
in accordance with $\tau=r^{c(k-1)}Q^k$ (\Cref{thm:tree-prime-power} and
\Cref{tab:Up}). Is the $r$-primary part of $K(\Gamma_{\ell,r^c})$
always $(\Z/r^c)^{k-1}$, and is each $l$-primary part with $l\neq r$ a
direct sum of $k$ copies of one group? How does the Eisenstein property
determine the $r$-primary part?

\textit{Even exponents.}
For even $\ell$, $-1$ need not be an $\ell$-th power modulo $N$, so the
Cayley graph may be directed. For odd primes, the canonical depth
remains $v_r(\ell)+1$. At $2$, however, the decomposition
$\U_{2^a}\cong C_2\times C_{2^{a-2}}$ for $a\ge2$ introduces
a sign component and the shifted depth $v_2(\ell)+2$.
Extending the nonvanishing and Eisenstein results requires a separate
$2$-adic analysis.

\bibliographystyle{amsplain}
\bibliography{power-residue-Fekete-and-Cayley-Graph}

\end{document}